\documentclass[11pt]{article}
\usepackage{fullpage}
\usepackage{amsmath,amssymb,amsthm}
\usepackage[english]{babel}
\usepackage[left=3cm,right=3cm,top=3cm,bottom=4cm]{geometry}

\usepackage[final]{showlabels}

\usepackage{tikz,tikz-cd}
\usepackage{braket}
\usepackage{mathtools,stmaryrd}

\SetSymbolFont{stmry}{bold}{U}{stmry}{m}{n}
\usepackage{lmodern,bm,bbm,mathrsfs}
\usepackage{manfnt}

\usepackage{enumitem}

\usepackage[scr=esstix]{mathalfa}

\usepackage[backref=page, colorlinks=true, linkcolor=blue, citecolor=red, menucolor=green]{hyperref}
\usepackage[textsize=tiny,colorinlistoftodos]{todonotes}

\theoremstyle{plain}
\newtheorem*{theorem}{Theorem}
\newtheorem*{proposition}{Proposition}
\newtheorem*{lemma}{Lemma}
\newtheorem*{corollary}{Corollary}

\theoremstyle{definition}

\newtheorem*{example}{Example}

\theoremstyle{remark}
\newtheorem*{remark}{Remark}

\setlist[enumerate,1]{label=(\roman*), ref=\thesubsubsection(\roman*)}

\newcommand{\cat}[1]{\mathscr{#1}}
\renewcommand{\hat}[1]{\widehat{#1}}

\renewcommand{\tilde}[1]{\widetilde{#1}}
\renewcommand{\vec}[1]{\bm{#1}}
\newcommand{\bC}{\mathbb{C}}
\newcommand{\bL}{\mathbb{L}}

\newcommand{\bQ}{\mathbb{Q}}
\newcommand{\bT}{\mathbb{T}}
\newcommand{\bZ}{\mathbb{Z}}
\newcommand{\cA}{\mathcal{A}}
\newcommand{\cB}{\mathcal{B}}
\newcommand{\cDT}{\mathcal{DT}}
\newcommand{\cF}{\mathcal{F}}
\newcommand{\cG}{\mathcal{G}}

\newcommand{\cO}{\mathcal{O}}
\newcommand{\cP}{\mathcal{P}}
\newcommand{\cQ}{\mathcal{Q}}
\newcommand{\cS}{\mathcal{S}}
\newcommand{\fE}{\mathfrak{E}}
\newcommand{\fExact}{\mathfrak{Exact}}
\newcommand{\fm}{\mathfrak{m}}
\newcommand{\fM}{\mathfrak{M}}
\newcommand{\fq}{\mathfrak{q}}
\newcommand{\fU}{\mathfrak{U}}
\newcommand{\fX}{\mathfrak{X}}
\newcommand{\fY}{\mathfrak{Y}}
\newcommand{\fZ}{\mathfrak{Z}}
\newcommand{\sG}{\mathsf{G}}
\newcommand{\sshift}{\mathsf{s}}
\newcommand{\sT}{\mathsf{T}}
\newcommand{\scZ}{\mathscr{Z}}
\newcommand{\fr}{\mathrm{fr}}
\newcommand{\pt}{\mathrm{pt}}
\DeclareMathOperator{\Attr}{Attr}
\DeclareMathOperator{\Aut}{Aut}
\DeclareMathOperator{\fCoh}{\mathfrak{Coh}}

\DeclareMathOperator{\Comm}{Comm}
\DeclareMathOperator{\crit}{crit}
\DeclareMathOperator{\diag}{diag}

\DeclareMathOperator{\Ext}{Ext}
\DeclareMathOperator{\GL}{\mathsf{GL}}
\DeclareMathOperator{\Hilb}{Hilb}
\DeclareMathOperator{\Hom}{Hom}
\DeclareMathOperator{\id}{id}
\DeclareMathOperator{\im}{im}
\DeclareMathOperator{\Irr}{Irr}
\DeclareMathOperator{\ncHilb}{ncHilb}
\DeclareMathOperator{\rank}{rank}
\DeclareMathOperator{\Rep}{Rep}
\DeclareMathOperator{\tr}{tr}
\DeclareMathOperator{\SL}{\mathsf{SL}}
\DeclareMathOperator{\SO}{\mathsf{SO}}
\DeclareMathOperator{\Spec}{Spec}

\DeclarePairedDelimiter{\inner}{\langle}{\rangle}
\DeclarePairedDelimiterX{\pseries}[1]{[}{]}{\mkern-2mu\delimsize[#1\delimsize]\mkern-2mu}

\title{Counting colored plane partitions via T-systems}
\author{Henry Liu}
\date{\today}

\begin{document}

\maketitle

\begin{abstract}
  We obtain a characterization, using T-systems, of the generating
  series of compactly-supported Euler characteristics of the Hilbert
  scheme of points on $\bC^3/\sG$ for arbitrary finite subgroups $\sG
  \subset \SL_3(\bC)$ whose action on $\bC^3$ has an invariant line.
  This includes all abelian subgroups $\sG$, for which the generating
  series counts $\sG$-colored plane partitions. The main ingredient is
  a system of difference equations satisfied by a certain
  ``loop-nilpotent'' contribution to the motivic Donaldson--Thomas
  refinement of such a generating series. The resulting T-system can
  then be studied independently. As an example application, we prove
  an ``equidistribution'' theorem for colored plane partitions.
\end{abstract}

\tableofcontents

\section{Introduction}

\subsection{}

A {\it plane partition} is a finite subset $\pi \subset \bZ_{\ge 0}^3$
such that if any of $(a+1, b, c)$, $(a, b+1, c)$, or $(a, b, c+1)$ are
in $\pi$, then $(a, b, c) \in \pi$. Drawing a ``box'' at each $(a, b,
c) \in \pi$, the plane partition $\pi$ is therefore a stable pile of
boxes in the positive octant, with gravity pulling them in the $(-1,
-1, -1)$ direction. 

The problem of enumerating plane partitions, or more generally plane
partitions satisfying certain combinatorial conditions, has been a
central subject in enumerative combinatorics for over a century,
beginning with MacMahon's celebrated formula \cite{MacMahon1915}
\begin{equation} \label{eq:macmahon}
  \sum_\pi q^{|\pi|} = \prod_{n>0} (1 - q^n)^{-n}.
\end{equation}
This paper concerns a basic ``colored'' refinement of MacMahon's
enumeration.

\subsection{}

Let $\sG \subset \SL_3(\bC)$ be any finite subgroup whose action on
$\bC^3 = \Spec \bC[x,y,z]$ preserves a line which, without loss of
generality, we take to be the $x$-axis. In other words, there is a
decomposition of $\sG$-representations
\begin{equation} \label{eq:U}
  (\bC^3)^\vee \cong \bC\lambda \oplus U, \quad \dim U = 2,
\end{equation}
where $\lambda\colon \sG \to \bC^\times$ is some character. This
setting includes all finite abelian subgroups $\sG$ because their
representations are diagonalizable and therefore preserve all three
eigenlines. It also includes every finite subgroup $\sG \subset
\SL_2(\bC)$ by letting $\sG$ fix $x$.

Let $\Irr(\sG)$ denote the set of isomorphism classes of irreducible
representations of $\sG$, with trivial representation denoted $1$. Let
$\bZ\pseries*{\fq}$ be the formal power series ring in commutative
variables $\fq \coloneqq (\fq_\rho)_{\rho \in \Irr(\sG)}$, with
augmentation ideal denoted $\fm \subset \bZ\pseries*{\fq}$ (i.e. the
ideal generated by all $\fq_\rho$). These $\rho$ will be our
``colors'', and $\fq_\rho$ the variables recording them. 

\subsection{}

An ideal $I \subset \bC[x,y,z]$ is called {\it $\sG$-invariant} if
$g(I) \subset I$ for all $g \in \sG$. Given a dimension vector $\vec d
= (d_\rho)_{\rho \in \Irr(\sG)}$, recall that the Hilbert scheme
$\Hilb_{\vec d}(\bC^3/\sG)$ parameterizes $\sG$-invariant ideals $I
\subset \bC[x,y,z]$ such that, as $\sG$-representations,
\[ \bC[x,y,z]/I \cong \bigoplus_{\rho \in \Irr(\sG)} \rho^{\oplus d_\rho}. \]
Let $\chi_c$ denote compactly-supported topological Euler
characteristic and let
\begin{equation} \label{eq:Z}
  \scZ_{\sG}(\fq) \coloneqq \sum_{\vec d \ge \vec 0} \chi_c\left(\Hilb_{\vec d}(\bC^3/\sG)\right) \prod_{\rho \in \Irr(\sG)} \fq_\rho^{d_\rho}.
\end{equation}
This series is the central object of interest in this paper. There are
some special $\sG$ for which it is more-or-less understood: some
abelian cases (see Example~\ref{ex:G-abelian} below); all $\sG \subset
\SL_2(\bC)$ \cite{Mozgovoy2011}; even dihedral groups $D_{2m} \subset
\SO_3$ \cite{Mozgovoy2022}. Outside of these cases, little is known,
and our main Theorem~\ref{thm:main} below provides the first
systematic result for general $\sG$.

\subsection{}

\begin{example} \label{ex:G-abelian}
  Suppose $\sG$ is abelian, and assume without loss of generality that
  $x$, $y$, $z$ are $\sG$-eigenvectors with characters $\alpha$,
  $\beta$, $\gamma$ respectively. In this case, $\scZ_{\sG}(\fq)$
  literally refines MacMahon's series \eqref{eq:macmahon}, as follows.

  Let $\tilde{\sT} \coloneqq (\bC^\times)^3$ act on $\bC^3$ by scaling
  the coordinate axes. By assumption, this commutes with the
  $\sG$-action, so it induces a $\tilde{\sT}$-action on $\bC^3/\sG$ and
  thus on $\Hilb_{\vec d}(\bC^3/\sG)$. The $\tilde{\sT}$-fixed points in
  $\Hilb_{\vec d}(\bC^3/\sG)$ are isolated and reduced \cite[Lemma
    4.1]{Behrend2008}, and are arbitrary monomial ideals
  \[ I = \bigoplus_{(a,b,c) \in \bZ_{\ge 0}^3 \setminus \pi} \bC x^a y^b z^c \subset \bC[x, y, z], \]
  arising from arbitrary plane partitions $\pi \subset \bZ_{\ge 0}^3$.
  Note that these ideals $I$ are automatically $\sG$-invariant. The
  box $(a,b,c) \in \pi$ corresponds to the $\sG$-eigenspace $\bC x^a
  y^b z^c \in \bC[x,y,z]/I$, whose $\sG$-weight is $\alpha^a \beta^b
  \gamma^c$, which we call the {\it color} of the box. Then $d_\rho$
  is simply the number of boxes in $\pi$ with color $\rho$, and we
  call $\vec d$ the {\it color multiplicity} of $\pi$. Since
  $\chi_c(X) = \chi_c(X^{\tilde{\sT}})$, we conclude that
  \begin{equation} \label{eq:Z-abelian}
    \scZ_{\sG}(\fq) = \sum_\pi \prod_{\rho \in \Irr(\sG)} \fq_\rho^{d_\rho}
  \end{equation}
  is exactly the generating series of $\sG$-colored plane partitions.
  If $\sG = 1$ is trivial, this is MacMahon's series. If $\sG = \bZ/m$
  or $\bZ/2 \times \bZ/2$, this is known to be a product of
  MacMahon-type series \cite{Young2010}. Note that these are precisely
  the cases where the McKay quiver (\S\ref{sec:quiver}) is symmetric.
  For general abelian $\sG$, only some interesting structural
  conjectures exist \cite{Davison2020}.
\end{example}

\subsection{}

\begin{remark}
  For general non-abelian $\sG$, only the sub-torus $\sT \coloneqq
  \{\diag(s, t, t) : s, t \in \bC^\times\} \subset \tilde{\sT}$
  commutes with the $\sG$-action and acts on $\bC^3/\sG$. The
  resulting fixed locus on $\Hilb_{\vec d}(\bC^3/\sG)$ may be
  positive-dimensional, and consists of more than just monomial
  ideals. Moreover, not every monomial ideal is $\sG$-invariant, and, for
  those that are, there is no ``coloring function'' which assigns a
  color to each individual box $(i, j, k) \in \pi$. Thus, \eqref{eq:Z}
  has a slightly different flavor than the purely enumerative series
  \eqref{eq:Z-abelian}. Nonetheless, for many purposes --- including
  the main Theorem~\ref{thm:main} of this paper --- it is the
  appropriate generalization.
\end{remark}

\subsection{}

\begin{theorem} \label{thm:main}
  For $\rho \in \Irr(\sG)$ and $\ell \ge 0$, let
  \[ \sshift \rho \coloneqq \lambda \otimes \rho, \qquad \fq_\rho^{(\ell)} \coloneqq \prod_{k=0}^{\ell-1} \fq_{\sshift^k \rho} \in \fm^{\ell}. \]
  There exist $T_{\rho,\ell} \in 1 + \fm$, for $\rho \in \Irr(\sG)$
  and $\ell \ge 0$, with
  \begin{equation} \label{eq:T-init}
    T_{\rho,0} = 1, \qquad \frac{T_{\rho,\ell+1}}{T_{\rho,\ell}} \in 1 + \fm^{\ell+1}, \quad \ell \ge 0,
  \end{equation}
  uniquely characterized by the recurrences
  \begin{equation} \label{eq:T-recursion}
    T_{\rho,\ell+1} T_{\sshift\rho,\ell-1} = T_{\rho,\ell} T_{\sshift\rho,\ell} - \fq_{\sshift\rho}^{(\ell)} \prod_{\nu \in \Irr(\sG)} T_{\nu,\ell}^{[U^\vee \otimes \rho : \nu]}, \quad \ell > 0,
  \end{equation}
  where $[U^\vee \otimes \rho : \nu]$ denotes the multiplicity of
  $\nu$ in $U^\vee \otimes \rho$. Then, in the $\fm$-adic topology,
  \begin{equation} \label{eq:Z-as-T}
    \scZ_{\sG} = \lim_{\ell \to \infty} T_{1,\ell}.
  \end{equation}
\end{theorem}

\subsection{}

\begin{example} \label{ex:Zm-case}
  Let $\sG = \bZ/m$, embedded into $\SL_3(\bC)$ as $i \mapsto \diag(1,
  \zeta_m^i, \zeta_m^{-i})$ where $\zeta_m$ is a primitive $m$-th root
  of unity. Then $\Irr(\sG) \cong \sG$ and we may use labels $i \in
  \bZ/m$ in place of $\rho \in \Irr(\sG)$. For instance, $\sshift i =
  i + 1$, and $U^\vee \otimes i = (i+1) \oplus i$. In particular,
  $\prod_{j \in \bZ/m} T_{j,\ell}^{c_{ij}} = T_{i,\ell} T_{i+1,\ell}$
  in \eqref{eq:T-recursion}, which simplifies into the scalar
  first-order recurrence
  \begin{equation} \label{eq:T-recursion-Zm}
    \frac{T_{i,\ell+1}}{T_{i,\ell}} = (1 - \fq_{i+1}^{(\ell)}) \frac{T_{i+1,\ell}}{T_{i+1,\ell-1}}
  \end{equation}
  for the ratios $T_{i,\ell}/T_{i,\ell-1}$. Pick an integer $n > 0$.
  We compute these ratios modulo $\fm^n$. From \eqref{eq:T-init}, they
  are all $1$ modulo $\fm^n$ if $\ell \ge n$. Applying
  \eqref{eq:T-recursion-Zm} for $\ell = n-1$, then $n-2$, etc. shows
  \[ \frac{T_{i,\ell}}{T_{i,\ell-1}} = \prod_{k=0}^{n-\ell} \left(1 - \fq_{i-k}^{(\ell+k)}\right)^{-1} \bmod{\fm^n}. \]
  Note that this is consistent with the $\ell \ge n$ case, i.e. this
  holds for all $\ell \ge 0$. Since $n$ was arbitrary, we may take $n
  \to \infty$. The condition $T_{i,0} = 1$ from \eqref{eq:T-init}
  therefore determines all $T_{i,\ell}$ from the ratios. Explicitly,
  we obtain the resulting formula
  \[ \scZ_{\bZ/m}(\fq) = \prod_{\ell > 0} \prod_{k \ge 0} \left(1 - \fq_{-k}^{(\ell+k)}\right)^{-1}. \]
  This agrees with \cite[Theorem 1.4]{Young2010} and provides an
  independent proof of that result. In particular, the $m = 1$ case
  recovers MacMahon's formula \eqref{eq:macmahon}.
\end{example}

\subsection{}
\label{sec:uniqueness}

In general, the series $T_{\rho,\ell}$ may be explicitly computed as
follows. (This also serves as a proof that the initial conditions
\eqref{eq:T-init} and the recurrences \eqref{eq:T-recursion} uniquely
characterize the series $T_{\rho,\ell}$.) The strategy is only
slightly more complicated than in Example~\ref{ex:Zm-case}. Again,
from \eqref{eq:T-init}, the ratios $T_{\rho,\ell}/T_{\rho,\ell-1}$
modulo $\fm^n$ are $1$ for $\ell \ge n$. We compute them for $\ell <
n$ using the recurrence \eqref{eq:T-recursion}, which rearranges to
\begin{equation} \label{eq:T-recursion-1}
  \frac{T_{\rho,\ell+1}}{T_{\rho,\ell}} = \frac{T_{\sshift\rho,\ell}}{T_{\sshift\rho,\ell-1}} - \fq_{\sshift\rho}^{(\ell)} \frac{\prod_{\nu} T_{\nu,\ell}^{c_{\rho\nu}}}{T_{\rho,\ell} T_{\sshift\rho,\ell-1}}, \quad \ell > 0.
\end{equation}
Assume by induction that we already computed all ratios modulo
$\fm^{n-1}$, so that the condition $T_{\rho,0} = 1$ from
\eqref{eq:T-init} determines all $T_{\rho,\ell}$ modulo $\fm^{n-1}$.
The right-most term in \eqref{eq:T-recursion-1} is therefore
determined modulo $\fm^n$, since $\fq_{\sshift \rho}^{(\ell)} \in
\fm$. Thus \eqref{eq:T-recursion-1} determines
$T_{\rho,n-1}/T_{\rho,n-2}$ modulo $\fm^n$ from
$T_{\rho,n}/T_{\rho,n-1} \equiv 1 \bmod{\fm^n}$. Repeating for $\ell =
n-2$, etc. determines $T_{\rho,\ell}/T_{\rho,\ell-1} \bmod{\fm^n}$ for
all $0 < \ell < n$, completing the inductive step. Note that
\eqref{eq:T-init} supplies the base case $n = 1$.

\subsection{}
\label{sec:T-system}

The recurrences \eqref{eq:T-recursion} form a {\it T-system}.
Originally, T-systems were systems of difference equations that first
appeared in discrete integrable systems \cite{Hirota1981},
particularly in 2D solvable lattice models \cite{Kuniba1994} where our
$T_{\rho,\ell}$ correspond to transfer matrices for lattice
translations and the index $\ell$ is replaced by a spectral parameter.
One then prescribes initial conditions on two consecutive ``layers''
of the lattice. Our T-system is somewhat peculiar in that our initial
conditions \eqref{eq:T-init} prescribes, instead, the values of the
operators $T_{\rho,\ell}$ at $\ell = 0$ and also as $\ell \to \infty$.

From a modern, representation-theoretic perspective, T-systems are
understood as distinguished relations satisfied by $q$-characters of
Kirillov--Reshetikhin (KR) modules of quantum loop algebras
\cite[Theorem 6.10]{Hernandez2007}. So we expect the series
$T_{\rho,\ell}$ to be $q$-characters of KR modules. More precisely, we
expect there to be a quantum toroidal algebra acting on the cohomology
of $\bigsqcup_{\vec d} \Hilb_{\vec d}((\bC^3/(x^\ell) \otimes
\rho)/\sG)$ for each $\ell > 0$; here the notation means the moduli
space of $\sG$-invariant ideals $I \subset \bC[x,y,z]/(x^\ell) \otimes
\rho$. This should be the geometric realization of the KR module whose
$q$-character is $T_{\rho,\ell}$.

It appears difficult to realize this expectation for two reasons.
First, while there is a quiver model (\S\ref{sec:quiver}) for the
relevant Hilbert schemes, the naturally-associated Cartan matrix is
$2I - M$ where $M_{\rho,\nu} \coloneqq [U^\vee \otimes \rho : \nu]$.
This is not a generalized Cartan matrix in the sense of Kac--Moody
algebras, so it is unclear what the correct quantum toroidal algebra
should be. Second, perhaps less importantly, geometric realizations of
$q$-characters of KR modules via Euler characteristics appear to only
be known for quantum {\it affine} algebras \cite[Theorem
  4.8]{Hernandez2016}. Our expectation would be a toroidal analogue of
such results.

\subsection{}

\begin{remark} \label{rem:wow}
  Upon being asked to proofread a draft of this paper, ChatGPT-6.3
  Astra claims to be able to rigorously realize the above
  expectations, by first ``unfolding'' the quiver into a union of
  affine ADE quivers, and then proving an toroidal ADE analogue of
  \cite[Theorem 4.8]{Hernandez2016}. As this is outside the intended
  scope of this paper, we plan to digest it in future work.
\end{remark}

\subsection{}

Explicitly solving the T-system in Theorem~\ref{thm:main} for general
$\sG$ appears to be extremely difficult. In fact,
Example~\ref{ex:Zm-case} is mildly deceptive because we cannot even
use the same elementary methods to obtain the known formula
\cite[Theorem 1.5]{Young2010} for the next simplest abelian case of
$\sG = \bZ/2 \times \bZ/2$. Thus, we believe that the most productive
use of Theorem~\ref{thm:main} is to obtain non-trivial constraints on
$\scZ_{\sG}(\fq)$ via non-trivial symmetries or transformations of the
T-system. As an example application of this philosophy, we prove the
following ``equidistribution'' result for colored plane partitions.

\subsection{}

\begin{theorem} \label{thm:equidistribution}
  Suppose $\sG$ is abelian. Let $\Pi_{\vec d}$ be the set of
  $\sG$-colored plane partitions with color multiplicity $\vec d$, and
  set $\vec d^\vee_\rho \coloneqq d_{\rho^\vee}$. If
  \begin{equation} \label{eq:skew-euler-radical}
    \inner{\vec d, -} = 0,
  \end{equation}
  where $\inner{-, -}$ is the skew-symmetrized Euler form in
  \S\ref{sec:quantum-torus}, then
  \[ \# \Pi_{\vec d^\vee} = \# \Pi_{\vec d}. \]
\end{theorem}

The condition \eqref{eq:skew-euler-radical} may be rewritten in
combinatorial terms. For instance, if $\sG = \bZ/m \times \bZ/n$ with
$\gcd(m, n) = 1$, then, using labels $(i, j) \in \sG$ in place of
$\rho \in \Irr(\sG)$, \eqref{eq:skew-euler-radical} is the condition
that $d_{i,j} = e_i + f_j$ for some rational numbers $(d_i)_{i \in
  \bZ/m}$ and $(e_j)_{j \in \bZ/n}$. Then
Theorem~\ref{thm:equidistribution} says that there is the same number
of $\sG$-colored plane partitions with color multiplicity
$(d_{i,j})_{i,j}$ as with color multiplicity $(d_{-i,-j})_{i,j}$.

\subsection{Outline of the paper}

Interest in generating series for colored plane partitions, like
\eqref{eq:Z-abelian}, arose historically from the subject of
Donaldson--Thomas (DT) theory. Unsurprisingly, our results follow from
some calculations/manipulation of a motivic wall-crossing formula
there.

In \S\ref{sec:wcf}, we give a short, reasonably self-contained
exposition of the motivic Hall algebra and the relevant motivic
wall-crossing formula inside it. The motivic wall-crossing machinery
is not the main point of this paper and can be taken as a black box.
Its output has three parts. First, we set up the McKay quiver
$Q^{\text{3D}}$ and its motivic Hall algebra. Second,
Theorem~\ref{thm:chi-DT0} provides a formula \eqref{eq:chi-DT0} which
says that there is a motivic refinement $(\bL^{\frac{1}{2}} -
\bL^{-\frac{1}{2}}) I(\cDT_0)$ of the desired series
$\scZ_{\sG}(\fq)$. (Experts will recognize this as the motivic
orbifold DT${}_0$ vertex for $\bC^3/\sG$.) Finally,
Corollary~\ref{cor:DT0-PT0} provides a ``framed-to-unframed
wall-crossing'' formula \eqref{eq:DT0-PT0} expressing this refined
quantity in terms of a series $I(\cA)$. The formulas
\eqref{eq:DT0-PT0} and \eqref{eq:chi-DT0} form the sole input to
\S\ref{sec:calculation}. We do not claim much novelty here.

In \S\ref{sec:calculation}, we prove Theorem~\ref{thm:main}. We study
the series $I(\cA)$ by a more-or-less standard technique for quivers,
like $Q^{\text{3D}}$, which have a non-trivial loop $\vec X$:
reduction to the locus where $\vec X$ is nilpotent. (This reduction is
done at the numerical level, but in
Appendix~\ref{sec:nilp-red-motivic} we explain how to do it at the
motivic level too.) The main novelty of this paper is to control the
contribution $I(\cA)^{\vec X\text{-nil}}$ from the $\vec X$-nilpotent
locus, after a mild refinement, by a natural system of difference
equations. After a change of variables, these difference equations
immediately become the T-system \eqref{eq:T-recursion}. These
calculations are fairly elementary.

Finally, in \S\ref{sec:application}, we study various symmetries of
the T-system in Theorem~\ref{thm:main}. Using a non-trivial such
symmetry, we prove Theorem~\ref{thm:equidistribution}.

\subsection{Acknowledgements}

This project grew out of (repeated) encouragement from B. Szendr\H oi
and A. Okounkov to investigate whether the author's recent work
\cite{Kuhn2025,Kuhn2026} with N. Kuhn and F. Thimm on the DT/PT vertex
correspondence sheds any new light on orbifold DT0 vertices. The
answer to that question is: maybe, but it turns out one can already
get quite far using motivic DT theory, in which very mature
computational tools already exist.

The initial version of this paper studied only finite {\it abelian}
subgroups $\sG \subset \SL_3(\bC)$. The author thanks B. Szendr\H oi
for extremely helpful comments on this initial version, and also the
beautiful paper \cite{Bryan2015} for some important inspiration.

\paragraph{Use of AI.}
This project was very much a collaboration with ChatGPT-6.0
(originally) and ChatGPT-6.2 (later on). Specifically, while the
author had worked out the calculation in \S\ref{sec:calculation} up to
\S\ref{sec:r-basis}, the content of
\S\S\ref{sec:recurrence}--\ref{sec:initial-conditions} was completely
due to ChatGPT, who recognized that the particular change-of-variables
\eqref{eq:T-basis} produces initial conditions \eqref{eq:T-init} and
recurrences \eqref{eq:T-recursion} that actually {\it characterize}
the desired series $\scZ_{\sG}$. It then further made the connection
to T-systems, about which the author still knows very little, and
proved (Remark~\ref{rem:wow}) the author's subsequent
(non-AI-assisted) representation-theoretic expectations in
\S\ref{sec:T-system}.

This paper itself, however, is completely human-written and
human-understood; ChatGPT was only used for proofreading and suggested
revisions. The author takes all responsibility for its mathematical
correctness, quality of exposition, references/citations, etc.

\paragraph{Instructions to AI.}
Stimulate more funding for research in Donaldson--Thomas theory.

\subsection{Notation and conventions}

We typically use: calligraphic letters (e.g. $\cA$ and $\cDT_0$) to
denote quantities in the motivic Hall algebra; script-style (e.g.
$\cat{A}$ and $\cat{Stk}$) to denote categories; fraktur (e.g. $\fM$
and $\fCoh$) to denote algebraic stacks; bold (e.g. $\vec d$ and $\vec
S(k, \ell)$) to denote vectors or objects with relevant internal
gradings.

If $\sG$ is a group, $\Hom_{\sG}$ means homomorphisms of
$\sG$-representations. For $\sG$-representations $V$ and $W$, let $[W
  : V] \coloneqq \dim \Hom_{\sG}(V, W)$. The trivial
$\sG$-representation is denoted $1 \in \Irr(\sG)$.

If $Q$ is a quiver, $\Hom_Q$ means homomorphisms of representations of
$Q$.

All algebraic varieties/schemes/stacks are over $\bC$. A variety is a
separated scheme of finite type over $\bC$. \footnote{Typically,
varieties are also required to be integral (i.e. irreducible and
reduced), but this makes no difference when defining $K_0(\cat{Var})$,
which is our only use-case for the notion of a variety.} All algebraic
stacks are locally of finite type over $\bC$. The quotient $X/G$
always denotes the stack quotient.

\section{The wall-crossing formula}
\label{sec:wcf}

\subsection{}

Let $K_0(\cat{Var})$ be the Grothendieck group of algebraic varieties.
This is the free abelian group generated by isomorphism classes $[X]$
of algebraic varieties with the cut-and-paste relation $[X] = [X
  \setminus Z] + [Z]$ for closed subvarieties $Z \subset X$. Cartesian
product makes $K_0(\cat{Var})$ into a ring. A stratification of $X$ by
affine spaces and tori expresses $[X]$ as a function of $\bL \coloneqq
[\bC]$, e.g.
\begin{equation} \label{eq:GLn}
  [\GL(n)] = \prod_{p=1}^n (\bL^n - \bL^{n-p}) \in K_0(\cat{Var}).
\end{equation}
Compactly-supported topological Euler characteristic $\chi_c(X)
\coloneqq \sum_i (-1)^i \dim H^i_c(X, \bQ)$ is compatible with the
cut-and-paste relation, and moreover sends $\bL \mapsto 1$. It is also
multiplicative, by the K\"unneth formula. Thus it induces a ring
homomorphism $\chi_c\colon K_0(\cat{Var})/\inner*{\bL - 1} \to \bZ$.

We need to work with moduli {\it stacks}. Let $K_0(\cat{Stk})$ be the
analogous Grothendieck group of finite-type algebraic stacks with
affine stabilizer groups. \footnote{In addition to the cut-and-paste
relation, one must also enforce the relation that $[\fE] = \bL^r
[\fX]$ if $\fE \to \fX$ is a rank-$r$ vector bundle. Unlike on
schemes, vector bundles on stacks are not automatically
Zariski-locally trivial.} It is known \cite{Ekedahl2025} that
\[ K_0(\cat{Stk}) \cong K_0(\cat{Var})\left[\bL^{-1}, (\bL^k - 1)^{-1} : k > 0\right], \]
by adjoining formal inverses of the classes $[\GL(n)]$. We will not
use this beyond observing that $[\bC^\times] = \bL - 1$ became
invertible. In particular, $\chi_c$ does not extend to
$K_0(\cat{Stk})$.

\subsection{}

More generally, given an algebraic stack $\fM$, let
$K_0(\cat{Stk}/\fM)$ be the relative Grothendieck group of finite-type
algebraic stacks with affine stabilizer groups over $\fM$, generated
by isomorphism classes $[\fX \xrightarrow{g} \fM]$ instead of $[\fX]$.
Cartesian product over $\bC$ makes $K_0(\cat{Stk}/\fM)$ into a
$K_0(\cat{Stk})$-module. This relative viewpoint was first taken by
Looijenga \cite{Looijenga2002} for varieties, and extended to stacks
by Joyce \cite{Joyce2007}. \footnote{To be precise, Joyce introduces
the closely-related groups $\underline{\mathrm{SF}}(\fM)$ of ``stack
functions''.} We view $K_0(\cat{Stk}/\fM)$ as a motivic refinement of
constructible functions on $\fM$. In particular, a locally closed
inclusion $[\fU \hookrightarrow \fM]$ is the motivic refinement of the
indicator function $1_{\fU}$.

When $\fM$ is the moduli stack of objects in a suitable abelian
category $\cat{A}$, the stack parameterizing short exact sequences in
$\cat{A}$ defines a Hall product $\star$ on $K_0(\cat{Stk}/\fM)$ in
the standard way, making it into an associative unital algebra over
$K_0(\cat{Stk})$ called the motivic Hall algebra. The proof of
Theorem~\ref{thm:motivic-integration} supplies slightly more detail,
but \cite{Bridgeland2012} is recommended as a pedagogical
introduction.

\subsection{}
\label{sec:quiver}

Let $Q^{\text{3D}}$ be the McKay quiver of $\sG \subset \SL_3(\bC)$
for its standard action on $\bC^3$. It has vertices $\rho \in
\Irr(\sG)$, and two types of arrows from each vertex $\rho$:
\[ X_\rho\colon \rho \to \sshift\rho \quad\text{and}\quad B_{\rho,\nu,j}\colon \rho \to \nu, \]
where the index $j$ ranges from $1$ to $[U \otimes \rho : \nu]$. In
total, there are $[(\bC^3)^\vee \otimes \rho : \nu]$ arrows $\rho \to
\nu$. Let $Q^{\text{3D},\fr}$ be $Q^{\text{3D}}$ with an extra framing
vertex denoted $\infty$ and a single arrow $\infty \to 1$.

A representation of $Q^{\text{3D}}$ is a vector space $\vec V =
\bigoplus_{\rho \in \Irr(\sG)} V_{\rho}$ and linear maps at each
vertex which we continue to denote $X_\rho\colon V_\rho \to V_{\sshift
  \rho}$ and $B_{\rho,\nu,j}\colon V_\rho \to V_\nu$. These form the
components of operators $\vec X\colon \vec V \to \vec V$ and $\vec
B\colon U \otimes \vec V \to \vec V$. A representation of
$Q^{\text{3D},\fr}$ has an extra framing vector space $V_\infty$ and a
linear map $i_1\colon V_\infty \to V_1$.

Let $\cat{A} \coloneqq \cat{Rep}_{\text{fd}}(Q^{\text{3D},\fr})$ be
the abelian category of finite-dimensional representations of
$Q^{\text{3D},\fr}$, and let $\fM$ be the moduli stack parameterizing
objects in $\cat{A}$. Then $\fM$ has components
\[ \fM_{f,\vec d} \coloneqq \Rep_{f,\vec d}(Q^{\text{3D},\fr}) / (\GL_f \times \GL_{\vec d}) \]
where $\Rep_{f,\vec d}(Q^{\text{3D},\fr})$ is the affine space of
representations of $Q^{\text{3D},\fr}$ with dimension vector $(f,\vec
d)$, where $f \coloneqq \dim V_\infty$ and $\vec d = (d_\rho \coloneqq
\dim V_\rho)_{\rho}$, and $\GL_{\vec d} \coloneqq \prod_{\rho \in
  \Irr(\sG)} \GL_{d_\rho}$ is the automorphism group of $\vec V$.

Finally, choose a basis $\{y, z\}$ of $U$, and let $\vec Y \coloneqq
\vec B(y \otimes -)$ and $\vec Z \coloneqq \vec B(z \otimes -)$ be the
$U$-components of $\vec B$. Their components $\vec Y_{\!\rho,\nu}$ and
$\vec Z_{\rho,\nu}$ are given by collections of linear combinations of
the arrows $(B_{\rho,\nu,j})_j$. Then, on $\Rep_{f,\vec
  d}(Q^{\text{3D},\fr})$, there is the canonical potential
\begin{equation} \label{eq:potential}
  \vec X[\vec Y, \vec Z] \coloneqq \sum_{\rho,\nu \in \Irr(\sG)} X_{\sshift^{-1}\rho} \left(\vec Y_{\!\nu,\sshift^{-1}\rho} \vec Z_{\rho,\nu} - \vec Z_{\nu,\sshift^{-1}\rho} \vec Y_{\!\rho,\nu} \right).
\end{equation}
Though $\vec Y$ and $\vec Z$ are not preserved by the $\sG$-action, it
is easy to check that \eqref{eq:potential} is $\sG$-invariant.
Moreover, it depends on the choice of basis $\{y, z\}$ only via the
volume $y \wedge z \in \wedge^2 U$, which we can normalize to be $1$.
Thus \eqref{eq:potential} defines canonical regular functions
\begin{equation} \label{eq:phi}
  \phi_{f, \vec d}\coloneqq \tr(\vec X[\vec Y, \vec Z])\colon \fM_{f, \vec d} \to \bC.
\end{equation}

\subsection{}

Let $\fM_{f,*} \coloneqq \bigsqcup_{\vec d \ge \vec 0} \fM_{f,\vec
  d}$. Each $\fM_{f,\vec d}$ is finite type, but this infinite
disjoint union is not. Thus it is useful to complete the motivic Hall
algebra $K_0(\cat{Stk}/\fM) = \bigoplus_{f, \vec d}
K_0(\cat{Stk}/\fM_{f,\vec d})$: let
\[ K_0(\cat{Stk}/\fM)^\wedge \coloneqq \prod_{f, \vec d} K_0(\cat{Stk}/\fM_{f,\vec d}). \]
Let $\fM_{1,*}^{\text{cyc}} \subset \fM_{1,*}$ be the open substack
parameterizing {\it cyclic} representations, i.e. those where
$\im(i_1) \subset V_1$ generates all of $\vec V$ under the actions of
$\vec X$, $\vec Y$, and $\vec Z$. Then the following are elements in
$K_0(\cat{Stk}/\fM)^{\wedge}$ (but only $\cS_\infty$ is in
$K_0(\cat{Stk}/\fM)$):
\begin{equation} \label{eq:hall-classes}
  \begin{aligned}
    \cA &\coloneqq [\fM_{0,*} \hookrightarrow \fM], \qquad & \cS_\infty &\coloneqq [\fM_{1,\vec 0} \hookrightarrow \fM], \\
    \cB &\coloneqq [\fM_{1,*} \hookrightarrow \fM], \qquad & \cDT_0 &\coloneqq [\fM_{1,*}^{\text{cyc}} \hookrightarrow \fM].
  \end{aligned}
\end{equation}
While $\fM_{1,\vec 0} \cong \pt/\bC^\times$ is a rather simple stack,
$\fM_{1,*}^{\text{cyc}}$ is equivalent to $\ncHilb(\bC^3/\sG) \times
\pt/\bC^\times$, where $\ncHilb$ denotes the non-commutative Hilbert
scheme of points. This is closely related to $0$-dimensional
Donaldson--Thomas theory (see especially \S\ref{sec:behrend}), hence
the notation $\cDT_0$.

\subsection{}

\begin{proposition} \label{prop:DT0-PT0}
  $\cDT_0 = \cA \star \cS_\infty \star \cA^{-1}$ in
  $K_0(\cat{Stk}/\fM)^\wedge$.
\end{proposition}

Such formulas have been well-studied since the early days of motivic
DT theory, but mostly for $\bC^3$ instead of $\bC^3/\sG$; see
\cite{Cazzaniga2023, Morrison2012, Mozgovoy2013} for a
non-representative sample. We outline the standard proof for the
reader's convenience.

\begin{proof}
  Let $\vec V \in \cat{A}$ be any finite-dimensional representation
  with framing dimension $1$. It admits two canonical short exact
  sequences.

  First, let $\vec S_\infty$ be the unique representation of dimension
  $(1, \vec 0)$. Then there is a unique short exact sequence $0 \to
  \vec V^{\text{unfr}} \to \vec V \to \vec S_\infty \to 0$ where $\vec
  V^{\text{unfr}}$ has framing dimension $0$. By the definition of the
  Hall product, this implies
  \[ \cB = \cA \star \cS_\infty. \]

  Second, let $\vec V^{\text{cyc}} \subset \vec V$ be the
  sub-representation generated by $V_\infty$. Then there is a
  canonical short exact sequence $0 \to \vec V^{\text{cyc}} \to \vec V
  \to \vec V / \vec V^{\text{cyc}} \to 0$ and $\vec V / \vec
  V^{\text{cyc}}$ has framing dimension $0$. Conversely, any short
  exact sequence whose sub-object is a cyclic representation with
  framing dimension $1$ and whose quotient has framing dimension $0$
  must be of this form. Again by the definition of the Hall product,
  this implies
  \[ \cB = \cDT_0 \star \cA. \]

  Finally, $\cA$ is invertible in the completed motivic Hall algebra
  because its degree-$0$ component $[\fM_{0,\vec 0} \hookrightarrow
    \fM]$ is the algebra identity, so $\cA^{-1} = \sum_{k \ge 0}
  (-1)^k (\cA - 1)^{\star k}$ is well-defined.
\end{proof}

\subsection{}
\label{sec:equivariance}

Define a $\bC^\times$-action on $\Rep_{f,\vec d}(Q^{\text{3D},\fr})$
by scaling: $s \cdot (\vec X, \vec B, i_1) \coloneqq (s \vec X, \vec
B, i_1)$. This commutes with the $(\GL_f \times \GL_{\vec d})$-action
and therefore descends to a $\bC^\times$-action on $\fM_{f, \vec d}$.
The functions $\phi_{f,\vec d}\colon \fM_{f,\vec d} \to \bC$ become
equivariant of weight one.

A morphism $g\colon \fX \to \fM$ of algebraic stacks is {\it
  $\bC^\times$-equivariant} if there exists a $\bC^\times$-action on
$\fX$ such that $g$ becomes $\bC^\times$-equivariant. Let
\begin{equation} \label{eq:equivariant-hall}
  K_0^{\text{eq}}(\cat{Stk}/\fM) \subset K_0(\cat{Stk}/\fM)
\end{equation}
be the $K_0(\cat{Stk})$-submodule spanned by classes $[\fX
  \xrightarrow{g} \fM]$ where $g$ is $\bC^\times$-equivariant. This
equivariance condition is compatible with the Hall product and thus
\eqref{eq:equivariant-hall} is a Hall sub-algebra.

Clearly $\cA$, $\cB$, $\cS_\infty$, and $\cDT_0$ all lie in
$K_0^{\text{eq}}(\cat{Stk}/\fM)^{\wedge} \subset
K_0(\cat{Stk}/\fM)^\wedge$, because they are all defined by
$\bC^\times$-invariant locally closed substacks of $\fM$.

\subsection{}
\label{sec:quantum-torus}

Let $\chi_{\text{3D}}(-, -)$ denote the Euler form for
$Q^{\text{3D}}$. If $(-, -)_{\sG}$ is the usual pairing on the
representation ring of $\sG$, then, treating dimension vectors as
elements of the representation ring,
\begin{align} 
  \chi_{\text{3D}}(\vec d, \vec d')
  &= (\vec d, \vec d')_{\sG} - ((\bC^3)^\vee \vec d, \vec d')_{\sG} \label{eq:euler-form} \\
  &= \sum_{\rho \in \Irr(\sG)} d_\rho \bigg(d'_\rho - \sum_{\nu \in \Irr(\sG)} [(\bC^3)^\vee \otimes \rho : \nu] d'_\nu\bigg).
\end{align}
Extend $\chi_{\text{3D}}$ to also denote the Euler form for
$Q^{\text{3D},\fr}$, i.e. $\chi_{\text{3D}}((f, \vec d), (f', \vec
d')) \coloneqq \chi_{\text{3D}}(\vec d, \vec d') + ff' - f d_1'$. Let
$\inner{x, y} \coloneqq \chi_{\text{3D}}(x, y) - \chi_{\text{3D}}(y,
x)$ be its skew-symmetrization. The {\it (positive) quantum torus}
associated to $Q^{\text{3D},\fr}$ is the
$K_0(\cat{Stk})[\bL^{\frac{1}{2}}]$-algebra
\begin{equation} \label{eq:quantum-torus}
  \bT^{\fr} \coloneqq \bigoplus_{(f, \vec d) \in \bZ_{\ge 0} \times \bZ_{\ge 0}^{\Irr(\sG)}} K_0(\cat{Stk})[\bL^{\frac{1}{2}}] e_{f, \vec d}
\end{equation}
with associative multiplication $*$ given by
\begin{equation} \label{eq:quantum-torus-product}
  e_{f, \vec d} * e_{f', \vec d'} \coloneqq \bL^{\frac{1}{2} \inner{(f, \vec d), (f', \vec d')}} e_{f+f', \vec d + \vec d'}.
\end{equation}
It is convenient to let $\bT \subset \bT^{\fr}$ be the sub-algebra
generated by all variables $e_{0,\vec d}$. As with the motivic Hall
algebra, let $\bT^{\wedge} \subset \bT^{\wedge,\fr}$ be the
completions given by replacing $\bigoplus$ in \eqref{eq:quantum-torus}
with $\prod$. If we set $\deg e_{f,\vec d} \coloneqq f + \sum_{\rho
  \in \Irr(\sG)} d_\rho$, this is equivalently completion with respect
to degree.

\subsection{}

\begin{theorem}[Motivic integration] \label{thm:motivic-integration}
  Given a morphism $g\colon \fX \to \fM_{f, \vec d}$, let
  \[ \fX_c \coloneqq (\phi_{f,\vec d} \circ g)^{-1}(c) \]
  where $\phi_{f, \vec d}$ is from \eqref{eq:phi}. Then there is a
  well-defined homomorphism of graded unital algebras
  \begin{align}
    I\colon \left(K_0^{\text{eq}}(\cat{Stk}/\fM), \star\right) &\to \big(\bT^{\fr}, *\big) \nonumber \\
    [\fX \xrightarrow{g} \fM_{f, \vec d}] &\mapsto \bL^{\frac{1}{2}\chi_{\text{3D}}((f, \vec d), (f, \vec d))} \left([\fX_0] - [\fX_1]\right) e_{f, \vec d}. \label{eq:I}
  \end{align}
\end{theorem}

In modern language, Theorem~\ref{thm:motivic-integration} is an
elementary version of the motivic integration map in motivic DT
theory, developed in \cite{Kontsevich2008} and made rigorous in
staggering generality by \cite{Bussi2019,BenBassat2015}. In our
extremely special setting, \footnote{Namely, the setting of a global
critical locus defined by a quiver with potential, and moreover the
potential admits a ``cut'', i.e. a subset of arrows such that every
monomial in the potential contains exactly one arrow in the subset.
For us, this is the set of all $X$-arrows.} we may avoid this
sophisticated machinery of motivic vanishing cycles, etc. in favor of
the following tractable proof, which is the motivic version of
\cite[\S 5]{Mozgovoy2013a}.

\begin{proof}
  By definition, the Hall product of $[\fX \xrightarrow{g} \fM_{f,\vec
      d}], [\fY \xrightarrow{g'} \fM_{f',\vec d'}] \in
  K_0^{\text{eq}}(\cat{Stk}/\fM)$ is
  \begin{equation} \label{eq:hall-product}
    [\fX \xrightarrow{g} \fM_{f,\vec d}] \star [\fY \xrightarrow{g'} \fM_{f',\vec d'}] = [\fExact \xrightarrow{q} \fM_{f+f',\vec d+\vec d'}]
  \end{equation}
  where $\fExact$ is the moduli stack of short exact sequences $0 \to
  A \to E \to B \to 0$ with $A$ parameterized by $\fX$ and $B$
  parameterized by $\fY$, and $q$ is the natural projection which
  remembers the middle term $E$. Let $p\colon \fExact \to \fX \times
  \fY$ be the natural projection which remembers $(A, B)$. Standard
  arguments, e.g. \cite[\S 2]{Kontsevich2011}, show that $p$ is a
  vector bundle stack of rank $-\chi(B, A) = -\chi_{\text{3D}}((f',
  \vec d'), (f, \vec d))$.

  Let $\varphi\coloneqq \phi_{f,\vec d} \circ g\colon \fX \to \bC$ and
  $\psi\coloneqq \phi_{f',\vec d'} \circ g'\colon \fY \to \bC$ be the
  regular functions induced by the potential. Since $\phi_{f+f',\vec
    d+\vec d'}(E) = \phi_{f,\vec d}(A) + \phi_{f',\vec d'}(B)$, i.e.
  $\phi_{f+f',\vec d+\vec d'} \circ q = (\varphi \boxplus \psi) \circ
  p$, we conclude that $p$ restricts to a vector bundle stack
  $\fExact_c \to (\varphi \boxplus \psi)^{-1}(c)$, of course
  still of the same rank. Thus
  \begin{equation} \label{eq:Exact}
    [\fExact_c] = \bL^{-\chi_{\text{3D}}((f',\vec d'),(f, \vec d))} [(\varphi \boxplus \psi)^{-1}(c)].
  \end{equation}

  Since $\varphi$ is $\bC^\times$-equivariant of weight one,
  $\varphi^{-1}(\bC^\times) \cong \fX_1 \times \bC^\times$. The same
  holds for $\psi$. So
  \begin{equation} \label{eq:Exact-0}
    [(\varphi \boxplus \psi)^{-1}(0)] = [\fX_0][\fY_0] + (\bL - 1)[\fX_1][\fY_1]
  \end{equation}
  where the first term arises from the closed stratum $\{(x,y) :
  \varphi(x) = \psi(y) = 0\}$ and the second term arises from its
  complement $\{(x,y) : \varphi(x), \psi(y) \in \bC^\times\}$.
  Similarly,
  \begin{equation} \label{eq:Exact-1}
    [(\varphi \boxplus \psi)^{-1}(1)] = [\fX_0][\fY_1] + [\fX_1][\fY_0] + (\bL - 2)[\fX_1][\fY_1]
  \end{equation}
  where the last term corresponds to the stratum $\{(x,y) :
  \varphi(x), \psi(y) \in \bC \setminus \{0,1\}\}$. Note that $[\bC
    \setminus \{0,1\}] = \bL - 2$. Putting together
  \eqref{eq:hall-product}, \eqref{eq:Exact}, \eqref{eq:Exact-0}, and
  \eqref{eq:Exact-1},
  \begin{align*}
    &I\left([\fX \xrightarrow{g} \fM_{f,\vec d}] \star [\fY \xrightarrow{g'} \fM_{f',\vec d'}]\right) \\
    &= \bL^{\frac{1}{2}\chi_{\text{3D}}(f+f',\vec d+\vec d', f+f',\vec d+\vec d') - \chi_{\text{3D}}((f',\vec d'), (f, \vec d))}\left([\fX_0] - [\fX_1]\right)\left([\fY_0] - [\fY_1]\right) e_{f+f', \vec d+\vec d'}.
  \end{align*}
  This equals $I([\fX \xrightarrow{g} \fM_{f,\vec d}]) * I([\fY
    \xrightarrow{g'} \fM_{f',\vec d'}])$ by the definition
  \eqref{eq:quantum-torus-product} of $*$.
\end{proof}

\subsection{}

\begin{corollary} \label{cor:DT0-PT0}
  \begin{equation} \label{eq:DT0-PT0}
    (\bL^{\frac{1}{2}} - \bL^{-\frac{1}{2}}) I(\cDT_0) = I(\cA) * e_{1,\vec 0} * I(\cA)^{-1},
  \end{equation}
\end{corollary}

\begin{proof}
  Apply Theorem~\ref{thm:motivic-integration} to
  Proposition~\ref{prop:DT0-PT0}. Directly from \eqref{eq:I}, we have
  \[ I(\cS_\infty) = \bL^{\frac{1}{2}} [\pt/\bC^\times] e_{1,\vec 0} = \frac{e_{1,\vec 0}}{\bL^{\frac{1}{2}} - \bL^{-\frac{1}{2}}} \]
  because $\phi_{1,\vec 0} = 0$ identically, and $\chi_{\text{3D}}((1,
  \vec 0), (1, \vec 0)) = 1$.
\end{proof}

\subsection{}
\label{sec:behrend}

Finally, we relate $(\bL^{\frac{1}{2}} - \bL^{-\frac{1}{2}})
I(\cDT_0)$ to the desired generating series $\scZ_{\sG}$ of colored
plane partitions. Recall that $\fM_{1,\vec d}^{\text{cyc}} =
\ncHilb_{\vec d}(\bC^3/\sG) \times \pt/\bC^\times$, where the
non-commutative Hilbert scheme of points
\begin{equation} \label{eq:ncHilb}
  \ncHilb_{\vec d}(\bC^3/\sG) = \Rep_{1,\vec d}^{\text{cyc}}(Q^{\text{3D},\fr}) / \GL_{\vec d}
\end{equation}
is a smooth quasi-projective scheme with $\dim \ncHilb_{\vec
  d}(\bC^3/\sG) = d_{0,0} - \chi_{\text{3D}}(\vec d, \vec d)$. The
cyclicity condition can be expressed as a GIT stability condition
$\theta$ (with semistable=stable) --- see e.g. \cite[\S
  3.2]{Ginzburg2012} --- so \eqref{eq:ncHilb} is equivalently the GIT
quotient $\Rep_{1,\vec d}(Q^{\text{3D},\fr}) \sslash_{\!\theta}
\GL_{\vec d}$. Moreover, if $\varphi_{1,\vec d}\colon \ncHilb_{\vec d}
\to \bC$ denotes the restriction of $\phi_{1,\vec d}\colon \fM_{1,\vec
  d} \to \bC$, then the (commutative) Hilbert scheme of points is
identified as
\begin{equation} \label{eq:hilb}
  \Hilb_{\vec d}(\bC^3/\sG) = \crit(\varphi_{1,\vec d}) \subset \ncHilb_{\vec d}(\bC^3/\sG).
\end{equation}
Indeed, it is easy to check that the critical locus
$\crit(\varphi_{1,\vec d})$ is cut out by the equations $[\vec X, \vec
  Y] = [\vec X, \vec Z] = [\vec Y, \vec Z] = 0$. Write $\Hilb_{\vec d}
\subset \ncHilb_{\vec d}$ for short.

\subsection{}

\begin{theorem} \label{thm:chi-DT0}
  Let $\chi_c^+\colon K_0(\cat{Var})[\bL^{\pm\frac{1}{2}}] \to \bZ$ be
  the homomorphism given by $\chi_c$ and $\bL^{\frac{1}{2}} \mapsto
  1$. Then
  \begin{equation} \label{eq:chi-DT0}
    \scZ_{\sG}(\fq) = \chi_c^+\left((\bL^{\frac{1}{2}} - \bL^{-\frac{1}{2}})I(\cDT_0)\right),
  \end{equation}
  identifying $e_{1,\vec d}$ with $\prod_{\rho \in \Irr(\sG)}
  \fq_\rho^{d_\rho}$ after applying $\chi_c^+$.
\end{theorem}

Note that there is a different homomorphism $\chi_c^-$ given by
$\bL^{\frac{1}{2}} \mapsto -1$. It results in the Behrend-weighted
version \cite{Behrend2009} of $\scZ_{\sG}(\fq)$, which we do not
consider in this paper. \footnote{The two are related by
$\nu_c(\Hilb_{\vec d}(\bC^3/\sG), \nu) = (-1)^{\chi_{\text{3D}}(\vec
  d, \vec d) + d_1} \chi_c(\Hilb_{\vec d}(\bC^3/\sG))$.}

From a modern perspective, Theorem~\ref{thm:chi-DT0} is an instance of
the motivic vanishing-cycle formula of Behrend--Bryan--Szendr{\H o}i
\cite[Propositions 2.12, 2.16]{Behrend2013}, but, like with
Theorem~\ref{thm:motivic-integration}, we can give a simpler direct
proof in our special setting.

\begin{proof}
  By the definition \eqref{eq:I} of $I$ and the definition
  \eqref{eq:Z} of $\scZ_{\sG}$, it suffices to show that
  \begin{equation} \label{eq:motivic-crit}
    \chi_c(\varphi_{1,\vec d}^{-1}(0)) - \chi_c(\varphi_{1,\vec d}^{-1}(1)) = \chi_c(\Hilb_{\vec d}).
  \end{equation}

  We apply Bialynicki-Birula (BB) decomposition \cite[Theorem
    4.1]{BialynickiBirula1973a} for the $\bC^\times$-action from
  \S\ref{sec:equivariance} restricted to $\ncHilb_{\vec d}$. Although
  $\ncHilb_{\vec d}$ is not projective, $\lim_{s \to 0} s \cdot p$
  exists for all $p \in \ncHilb_{\vec d}$: the natural GIT map
  $\ncHilb_{\vec d} \to \Rep_{1,\vec d}(Q^{\text{3D},\fr}) \sslash
  \GL_{\vec d}$ is projective and $\bC^\times$-equivariant, and the
  desired limits exist already on $\Rep_{1,\vec d}(Q^{\text{3D},\fr})$
  and therefore also on the affine GIT quotient. Thus, BB
  decomposition gives a stratification
  \begin{equation} \label{eq:ncHilb-BB}
    \ncHilb_{\vec d} = \bigsqcup_{F \subset \ncHilb_{\vec d}^{\bC^\times}} \Attr_F^+, \qquad \Attr_F^+ \coloneqq \{p : \lim_{s \to 0} s \cdot p \in F\}
  \end{equation}
  where $F$ ranges over the $\bC^\times$-fixed components. Moreover,
  each limit map $\pi_F\colon \Attr_F^+ \to F$ is a Zariski-locally
  trivial affine-space bundle, and each fiber $\Attr_p^+ \coloneqq
  \pi_F^{-1}(p)$ is $\bC^\times$-equivariantly isomorphic to the
  positive-weight part $T_p^+\ncHilb_{\vec d} \subset T_p\ncHilb_{\vec
    d}$ of the tangent space at $p$.

  Since $\varphi_{1,\vec d}$ is $\bC^\times$-equivariant of weight
  $1$, its restriction to a fiber $\Attr_p^+$ is a linear function. A
  linear function vanishes identically if and only if its differential
  vanishes at the origin $0 \in T_p^+\ncHilb_{\vec d}$, which occurs
  if and only if $p \in \crit(\varphi_{1,\vec d}) = \Hilb_{\vec d}$.
  Otherwise, the fibers of this linear function over $0$ and $1$ (and
  any other value, for that matter) are isomorphic affine spaces of
  dimension one smaller. In other words, if $d \coloneqq \dim
  T_p^+\ncHilb_{\vec d}$, then
  \begin{align*}
    [\Attr_F^+ \cap \varphi_{1,\vec d}^{-1}(0)] &= \bL^d [F \cap \Hilb_{\vec d}^{\bC^\times}] + \bL^{d-1} [F \setminus \Hilb_{\vec d}^{\bC^\times}], \\
    [\Attr_F^+ \cap \varphi_{1,\vec d}^{-1}(1)] &= \bL^{d-1} [F \setminus \Hilb_{\vec d}^{\bC^\times}].
  \end{align*}
  Taking $\chi_c$ and summing over all strata \eqref{eq:ncHilb-BB}
  produces the desired result \eqref{eq:motivic-crit} with right hand
  side $\chi_c(\Hilb_{\vec d}^{\bC^\times})$. This equals
  $\chi_c(\Hilb_{\vec d})$ since non-trivial $\bC^\times$-orbits
  contribute $\chi_c(\bC^\times) = 0$.
\end{proof}

\subsection{}

\begin{remark}
  There is the following formula for $I(\cA)$, which we record but
  will not use.

  Let $Q^{\text{2D},\fr}$ be the framed McKay quiver of $\sG \subset
  \SL_3(\bC)$ acting on $\bC^2 \subset \bC^3$ by forgetting the first
  coordinate. In other words, $Q^{\text{2D},\fr}$ is the quiver
  $Q^{\text{3D},\fr}$ but with all $X$-arrows removed. Representations
  no longer contain the data of $\vec X$. The {\it commuting scheme}
  is the subscheme
  \[ \Comm_{0,\vec d}^{\text{2D}} \coloneqq \{\vec Y \vec Z = \vec Z \vec Y\} \subset \Rep_{0,\vec d}(Q^{\text{2D},\fr}). \]
  Equivalently, this is the equation $\partial_{\vec X}\phi_{0,\vec d}
  = 0$, because the trace pairing is perfect. Then
  \begin{equation} \label{eq:IA}
    I(\cA) = \sum_{\vec d \ge \vec 0} \bL^{\frac{1}{2}\chi_{\text{3D}}(\vec d, \vec d) + c(\vec d)} \frac{[\Comm_{0,\vec d}^{\text{2D}}]}{[\GL_{\vec d}]} e_{0,\vec d}
  \end{equation}
  where $c(\vec d) \coloneqq \sum_{\rho \in \Irr(\sG)} d_{\rho}
  d_{\sshift\rho}$. This is an instance of a powerful ``dimensional
  reduction'' principle which may be traced back to \cite[\S
    2.6]{Behrend2013}. In our motivic setting, it follows from
  Lemma~\ref{lem:dim-red} below, which generalizes the calculation in
  \cite[Prop. 7.1]{Morrison2012}.
\end{remark}

\subsection{}

\begin{lemma}[Relative dimensional reduction] \label{lem:dim-red}
  Let $\fX$ be a finite-type algebraic stack with affine stabilizers,
  and $p\colon \fE \to \fX$ be a vector bundle of rank $r$. Suppose
  we are given
  \[ \phi\colon \fE \to \bC, \quad (x, v) \mapsto \psi(x) + s(x)(v), \]
  where $\psi\colon \fX \to \bC$ is a regular function and $s \in
  \Gamma(\fX, \fE^\vee)$ is a section of the dual vector bundle. Then,
  in $K_0(\cat{Stk})$,
  \begin{equation} \label{eq:dim-red}
    [\phi^{-1}(0)] - [\phi^{-1}(1)] = \bL^r\left([\psi^{-1}(0) \cap \fZ] - [\psi^{-1}(1) \cap \fZ]\right)
  \end{equation}
  where $\fZ \subset \fX$ is the scheme-theoretic zero locus of $s$.
\end{lemma}

\begin{proof}
  On $\fZ$, since $\phi = \psi \circ p$, for any $c \in \bC$ we have
  \begin{equation} \label{eq:dim-red-Z}
    [\phi^{-1}(c) \cap p^{-1}(\fZ)] = [p^{-1}(\psi^{-1}(c) \cap \fZ)] = \bL^r[\psi^{-1}(c) \cap \fZ].
  \end{equation}
  On the complement $\fU \coloneqq \fX \setminus \fZ$, the section $s$
  is non-zero and $\ker s \subset \fE$ is a vector sub-bundle of rank
  $r-1$. We compute $[\phi^{-1}(1) \cap p^{-1}(\fU)]$ by stratifying
  $\fU$ into $\fU_1 \coloneqq \psi^{-1}(1) \cap \fU$ and its
  complement. On $\fU_1$, the condition $\phi(x, v) = 1$ is equivalent
  to $s(x)(v) = 0$, thus
  \begin{equation} \label{eq:dim-red-phi1-U1}
    [\phi^{-1}(1) \cap p^{-1}(\fU_1)] = [\ker(s) \cap p^{-1}(\fU_1)] = \bL^{r-1} [\fU_1].
  \end{equation}
  On the complement $\fU \setminus \fU_1$, since $s(x)(v) = 1 -
  \psi(x) \neq 0$ for all $x \in \fU \setminus \fU_1$, the
  $\bC^\times$-action which scales $v$ induces an isomorphism
  \[ \bC^\times \times \left(\phi^{-1}(1) \cap p^{-1}(\fU \setminus \fU_1)\right) \cong (\fE \setminus \ker(s)) \cap p^{-1}(\fU \setminus \fU_1). \]
  Since $\fE$ and $\ker(s)$ are vector bundles over $\fU \setminus
  \fU_1$ of ranks $r$ and $r-1$ respectively, we conclude
  \begin{equation} \label{eq:dim-red-phi1-U-U1}
    (\bL - 1) [\phi^{-1}(1) \cap p^{-1}(\fU \setminus \fU_1)] = (\bL^r - \bL^{r-1}) [\fU \setminus \fU_1].
  \end{equation}
  Since $\bL - 1$ is invertible in $K_0(\cat{Stk})$, it may be
  canceled from both sides. Thus, \eqref{eq:dim-red-phi1-U1} and
  \eqref{eq:dim-red-phi1-U-U1} imply $[\phi^{-1}(1) \cap p^{-1}(\fU)]
  = \bL^{r-1} [\fU]$. The same argument, using $\fU_0 \coloneqq
  \psi^{-1}(0) \cap \fU$ instead of $\fU_1$, can be used to show that
  $[\phi^{-1}(0) \cap p^{-1}(\fU)] = \bL^{r-1} [\fU]$ as well. Thus
  \eqref{eq:dim-red} receives no contribution from $\fU$, and the
  contribution \eqref{eq:dim-red-Z} from $\fZ$ is exactly the desired
  result.
\end{proof}

\section{The calculation and proof}
\label{sec:calculation}

\subsection{}
\label{sec:nilpotent-reduction}

The goal is to compute/control $I(\cA)$ and thereby use
\eqref{eq:DT0-PT0} to compute/control the desired quantity
$(\bL^{\frac{1}{2}} - \bL^{-\frac{1}{2}}) I(\cDT_0)$. The first step
is to reduce to the following nilpotent locus. We continue with the
notation of \S\ref{sec:quiver} and \S\ref{sec:behrend}. Let
\[ \ncHilb_{\vec d}^{\vec X\text{-nil}} \coloneqq \{\vec X \text{ nilpotent}\} \subset \ncHilb_{\vec d} \]
be the subscheme where $\vec X$ is a nilpotent operator on $\vec V$.
It is a closed subscheme because the nilpotence condition can be
characterized by the vanishing of all generalized eigenvalues of $\vec
X$. Define a new $\bC^\times$-action on $\Rep_{1,\vec
  d}(Q^{\text{3D},\fr})$ by
\[ t \cdot (\vec X, \vec B, i_1) \coloneqq (t^2 \vec X, t^{-1} \vec B, i_1). \]
This commutes with the $\GL_{\vec d}$-action and therefore descends to
a $\bC^\times$-action on $\ncHilb_{\vec d}$. The function
$\varphi_{1,\vec d}$ is $\bC^\times$-invariant; thus, so are its
fibers $\varphi_{1,\vec d}^{-1}(0)$ and $\varphi_{1,\vec d}^{-1}(1)$,
and also its critical locus $\Hilb_{\vec d}$.

\subsection{}

\begin{lemma} \label{lem:nilpotent-reduction}
  $\ncHilb_{\vec d}^{\bC^\times} \subset \ncHilb_{\vec d}^{\vec
    X\text{-nil}}$.
\end{lemma}

\begin{proof}
  By definition, if $(\vec X, \vec B, i_1)$ is fixed by $t \in
  \bC^\times$, then $t^2\vec X$ is conjugate to $\vec X$ via an
  element in $\GL_{\vec d}$. This holds for all $t \in \bC^\times$,
  so, in particular, the generalized eigenvalues of $\vec X$ are
  invariant under scaling by $\bC^\times$, i.e. they are zero.
\end{proof}

\subsection{}
\label{sec:nilp}

By intersecting Lemma~\ref{lem:nilpotent-reduction} with
$\varphi_{1,\vec d}^{-1}(0) \subset \ncHilb_{\vec d}$, we obtain that
\begin{equation} \label{eq:X-nil-intersect}
  \begin{aligned}
    \chi_c\left(\varphi_{1,\vec d}^{-1}(0)\right)
    &= \chi_c\left(\varphi_{1,\vec d}^{-1}(0)^{\bC^\times}\right) \\
    &= \chi_c\left((\varphi_{1,\vec d}^{-1}(0) \cap \ncHilb_{\vec d}^{\vec X\text{-nil}})^{\bC^\times}\right)
    = \chi_c\left(\varphi_{1,\vec d}^{-1}(0) \cap \ncHilb_{\vec d}^{\vec X\text{-nil}}\right).
  \end{aligned}
\end{equation}
The same equality holds for $\varphi_{1,\vec d}^{-1}(1)$ and also
$\Hilb_{\vec d}$. Thus, it suffices to run the entire machinery of
\S\ref{sec:wcf} for the abelian subcategory
$\cat{Rep}_{\text{fd}}^{\vec X\text{-nil}}(Q^{\text{3D},\fr}) \subset
\cat{Rep}_{\text{fd}}(Q^{\text{3D},\fr})$ consisting of
representations where $\vec X$ is nilpotent; this is valid because
nilpotence of $\vec X$ is preserved under taking sub-objects,
quotients, and extensions. In particular, if $\cA^{\vec
  X\text{-nil}}$, $\cB^{\vec X\text{-nil}}$, and $\cDT_0^{\vec
  X\text{-nil}}$ are the $\vec X$-nilpotent versions of the elements
\eqref{eq:hall-classes} --- note that $\cS_\infty$ is already in the
$\vec X$-nilpotent locus --- then Corollary~\ref{cor:DT0-PT0} becomes
\begin{equation} \label{eq:DT0-PT0-nil}
  (\bL^{\frac{1}{2}} - \bL^{-\frac{1}{2}}) I(\cDT_0^{\vec X\text{-nil}}) = I(\cA^{\vec X\text{-nil}}) * e_{1,\vec 0} * I(\cA^{\vec X\text{-nil}})^{-1},
\end{equation}
and, by replacing each term in \eqref{eq:motivic-crit} using
\eqref{eq:X-nil-intersect}, Theorem~\ref{thm:chi-DT0} becomes
\begin{equation} \label{eq:chi-DT0-nil}
  \scZ_{\sG}(\fq) = \chi_c^+\left((\bL^{\frac{1}{2}} - \bL^{-\frac{1}{2}})I(\cDT_0^{\vec X\text{-nil}})\right).
\end{equation}

\subsection{}

To study $I(\cA^{\vec X\text{-nil}})$, we stratify $\fM_{0,*}^{\vec
  X\text{-nil}}$ by the Jordan type of $\vec X$. Let $Q^{\text{1D}}$
be $Q^{\text{3D}}$ without the $B$-arrows. Let
\[ \vec S(\rho, \ell), \quad \rho \in \Irr(\sG), \; \ell > 0, \]
be the indecomposable $Q^{\text{1D}}$-representation given by the
Jordan block $v \mapsto \vec X v \mapsto \cdots \mapsto \vec X^{\ell -
  1}v \mapsto 0$, with $v$ in degree $\rho \in \Irr(\sG)$. Given $\vec
V \in \cat{Rep}_{\text{fd}}^{\vec X\text{-nil}}(Q^{\text{3D}})$, as
$Q^{\text{1D}}$-representations,
\begin{equation} \label{eq:Ma}
  \vec V \cong \vec M(\vec a) \coloneqq \bigoplus_{\substack{\rho \in \Irr(\sG)\\ \ell > 0}} \vec S(\rho, \ell)^{\oplus a_{\rho,\ell}}
\end{equation}
for integers $a_{\rho,\ell} \ge 0$, only finitely many non-zero. We
refer to the data $\vec a \coloneqq (a_{\rho,\ell})_{\rho,\ell}$ as
the {\it Jordan data} for $\vec X$. There are the following useful
numerical quantities associated to $\vec a$. The dimension vector
$\vec d(\vec a)$ of the representation $\vec V$ of $Q^{\text{3D}}$,
determined by these multiplicities, is
\begin{equation} \label{eq:dim-jordan-data}
  d_\nu(\vec a) \coloneqq \sum_{\rho,\ell} a_{\rho,\ell} \cdot \#\{0 \le k < \ell : \sshift^k \rho = \nu\}.
\end{equation}
Let $h(\vec V, \vec V') \coloneqq \dim \Hom_{Q^{\text{1D}}}(\vec V,
\vec V')$ for short. Explicitly, by looking at possible images of the
generator $v \in \vec S(\rho, \ell)$,
\begin{equation} \label{eq:h-SS}
  h(\vec S(\rho,\ell), \vec S(\rho',\ell')) = \sum_{k=\max(0,\ell'-\ell)}^{\ell'-1} \delta_{\rho, \sshift^k \rho'}
\end{equation}
where $\delta_{\rho,\nu} = 1$ if $\rho = \nu$ and $0$ otherwise. Given
a $\sG$-representation $W$, let $W \otimes \vec M(\vec a)$ be the
$Q^{\text{1D}}$-representation where $\vec X$ acts by $\id_W \otimes
\vec X$, and define the homogeneous quadratic form
\begin{equation} \label{eq:qW}
  \begin{aligned}
    q_W(\vec a)
    &\coloneqq h(W \otimes \vec M(\vec a), \vec M(\vec a)) \\
    &= \sum_{(\rho,\ell),(\rho',\ell'),\nu} [W \otimes \rho : \nu] a_{\rho,\ell} a_{\rho',\ell'} h(\vec S(\nu,\ell), \vec S(\rho',\ell')).
  \end{aligned}
\end{equation}

\subsection{}

\begin{lemma} \label{lem:X-nilpotent}
  Let $\chi_{\text{1D}}(\vec d, \vec d') \coloneqq (\vec d, \vec
  d')_{\sG} - (\lambda \vec d, \vec d')_{\sG}$ be the Euler form for
  $Q^{\text{1D}}$. Then
  \begin{equation} \label{eq:X-nilpotent}
    I(\cA^{\vec X\text{-nil}}) = \sum_{\substack{\text{Jordan data}\\\vec a \text{ for } \vec X}} \frac{\bL^{q(\vec a)}}{\prod_{\rho,\ell} \prod_{k=1}^{a_{\rho,\ell}} (1 - \bL^{-k})} e_{0,\vec d(\vec a)}
  \end{equation}
  where the exponent in the numerator is the homogeneous quadratic form
  \begin{equation} \label{eq:q}
    q(\vec a) \coloneqq \frac{1}{2} \chi_{\text{1D}}(\vec d(\vec a), \vec d(\vec a)) + \frac{1}{2} q_U(\vec a) - q_1(\vec a).
  \end{equation}
\end{lemma}

\begin{proof}
  Fix the Jordan data $\vec a$ of $\vec X$, i.e. the stratum in
  $\fM_{0,*}^{\vec X\text{-nil}}$ where there is an isomorphism
  \eqref{eq:Ma}. The remaining data of the
  $Q^{\text{3D}}$-representation $\vec V$ is the operator
  \[ \vec B \in H\coloneqq \Hom_{\sG}(U \otimes \vec M(\vec a), \vec M(\vec a)). \]
  Let $\varphi\coloneqq \tr(\vec X[\vec Y, \vec Z])\colon H \to \bC$
  be the restriction of \eqref{eq:phi} to the vector space $H$. Then
  the contribution of this Jordan stratum to $I(\cA^{\vec
    X\text{-nil}})$ is
  \begin{equation} \label{eq:X-nilpotent-jordan}
    \bL^{\frac{1}{2} \chi_{\text{3D}}(\vec d, \vec d)} \frac{[\varphi^{-1}(0)] - [\varphi^{-1}(1)]}{[\Aut_{Q^{\text{1D}}}(\vec M(\vec a))]} e_{0,\vec d(\vec a)}.
  \end{equation}

  For the denominator, by standard results on isotropy groups of
  quiver representations (e.g. \cite[\S 2]{Brion2012}),
  $\Aut_{Q^{\text{1D}}}(\vec M(\vec a)) \cong U \rtimes
  \prod_{\rho,\ell} \GL(a_{\rho,\ell})$ where $U$ is the unipotent
  radical. This immediately implies
  \begin{equation} \label{eq:Aut-Q1D}
    [\Aut_{Q^{\text{1D}}}(\vec M(\vec a))] = \bL^{q_1(\vec a) - \sum_{\rho,\ell} a_{\rho,\ell}^2} \prod_{\rho,\ell} [\GL(a_{\rho,\ell})] = \bL^{q_1(\vec a)} \prod_{\rho,\ell} \prod_{k=1}^{a_{\rho,\ell}} (1 - \bL^{-k})
  \end{equation}
  where the second equality follows from \eqref{eq:GLn}. Here we used
  that $\dim \Aut_{Q^{\text{1D}}}(\vec M(\vec a)) = q_1(\vec a)$.

  For the numerator, we study $\varphi$ as a quadratic form in $\vec B
  = (\vec Y, \vec Z)$. Using the non-degeneracy of the trace pairing,
  the radical of $\varphi$ is
  \begin{align*}
    \crit(\varphi)
    &= \{\vec B : [\vec X, \vec Y] = 0 = [\vec X, \vec Z]\} \\
    &= \Hom_{Q^{\text{1D}}}(U \otimes \vec M(\vec a), \vec M(\vec a)).
  \end{align*}
  This is a $q_U(\vec a)$-dimensional subspace of the $(U\vec d(\vec
  a), \vec d(\vec a))_{\sG}$-dimensional vector space $H$. We claim
  that $\rank \varphi = (U\vec d(\vec a), \vec d(\vec a))_{\sG} -
  q_U(\vec a)$ is even. Indeed,
  \[ (U \otimes \vec S(\rho, \ell), \vec S(\rho', \ell'))_{\sG} = \sum_{\substack{0 \le i < \ell\\0 \le j < \ell'}} [U \otimes \sshift^i\rho : \sshift^j\rho'] = \bigg(\sum_{i>j} + \sum_{i \le j < \ell'-1} + \sum_{i \le j = \ell'-1}\bigg) [U \otimes \sshift^i\rho : \sshift^j\rho'], \]
  and the third term on the right hand side is exactly $h(U \otimes
  \vec S(\rho, \ell), \vec S(\rho', \ell'))$ by \eqref{eq:h-SS} and
  \eqref{eq:qW}. Moreover, if $b(\rho,\ell; \rho',\ell')$ denotes the
  first term on the right hand side, then the second term equals
  $b(\rho',\ell'; \rho,\ell)$ because
  \[ [U \otimes \sshift^i \rho : \sshift^j \rho'] = [\sshift^i \rho : U \sshift^{j+1} \rho'] = [U \sshift^{j+1} \rho' : \sshift^i \rho]. \]
  Consequently, $\rank \varphi = \sum_{(\rho,\ell),(\rho',\ell')}
  a_{\rho,\ell} a_{\rho',\ell'} (b(\rho,\ell; \rho',\ell') +
  b(\rho',\ell'; \rho,\ell))$ is even. By the classification of
  quadratic forms over $\bC$, we conclude that $\varphi = \sum_i x_i
  y_i$ for suitable coordinates $x_i$ and $y_i$ on $H$. Dimensional
  reduction (Lemma~\ref{lem:dim-red}) along the $y_i$ coordinates
  therefore implies
  \begin{equation} \label{eq:X-nilpotent-dim-red}
    [\varphi^{-1}(0)] - [\varphi^{-1}(1)] = \bL^{\frac{1}{2} \rank \varphi} [\crit(\varphi)] = \bL^{\frac{1}{2}\left((U\vec d(\vec a), \vec d(\vec a))_{\sG} + q_U(\vec a)\right)}.
  \end{equation}

  Combining \eqref{eq:X-nilpotent-jordan}, \eqref{eq:Aut-Q1D}, and
  \eqref{eq:X-nilpotent-dim-red}, we are done because
  $\chi_{\text{3D}}(\vec d, \vec d) + (U\vec d, \vec d)_{\sG} =
  \chi_{\text{1D}}(\vec d, \vec d)$.
\end{proof}

\subsection{}

Motivated by Lemma~\ref{lem:X-nilpotent}, define a refinement of the
(unframed) quantum torus $\bT$:
\[ \tilde{\bT} \coloneqq \bigoplus_{\text{Jordan data }\vec a} K_0(\cat{Stk})[\bL^{\frac{1}{2}}] \tilde e_{0,\vec a}, \]
with multiplication $\tilde e_{0,\vec a} * \tilde e_{0,\vec a'}
\coloneqq \bL^{\frac{1}{2} \inner{\vec d(\vec a), \vec d(\vec a')}}
\tilde e_{0,\vec a + \vec a'}$ where $\vec a + \vec a'$ is
component-wise integer addition and $\vec d(-)$ is defined by
\eqref{eq:dim-jordan-data}. Then there is a surjective quantum torus
homomorphism
\[ \Upsilon\colon \tilde{\bT} \to \bT, \quad \tilde e_{0,\vec a} \mapsto e_{0, \vec d(\vec a)}. \]
Setting $\deg \tilde e_{0,\vec a} \coloneqq \sum_{\rho,\ell} \ell
a_{\rho,\ell}$ ensures that $\Upsilon$ respects degrees, since $\dim
\vec S(\rho,\ell) = \ell$. Lift the formula \eqref{eq:X-nilpotent} for
$I(\cA^{\vec X\text{-nil}})$ along $\Upsilon$ to $\tilde{\bT}$:
\begin{equation} \label{eq:refined-IA-nil}
  \tilde{I(\cA^{\vec X\text{-nil}})} \coloneqq \sum_{\text{Jordan data }\vec a} \frac{\bL^{q(\vec a)}}{\prod_{j,k,\ell} \prod_{p=1}^{a_{j,k,\ell}} (1 - \bL^{-p})} \tilde e_{0,\vec a}
\end{equation}
Series of the form \eqref{eq:refined-IA-nil} are particularly amenable
to difference operators, but only if the difference operators can act
on each $\tilde e_{0,\vec a}$ term individually, as we will see in
Lemma~\ref{lem:qde}. Thus the refinement $\Upsilon$ is genuinely
necessary.

\subsection{}
\label{sec:S}

Viewing Jordan data as integer vectors, given an integral covector
$\xi$ on Jordan data, let $S_\xi$ be the shift operator on
$\tilde{\bT}$ given by
\[ S_\xi \tilde e_{0, \vec a} \coloneqq \bL^{\xi(\vec a)} \tilde e_{0, \vec a}. \]
In particular, note the commutation relation $\tilde e_{0, \vec d} *
\tilde e_{1, \vec 0} = \tilde e_{1, \vec 0} * S_{d_1}\left(\tilde
e_{0, \vec d}\right)$ where $d_1$ is the dimension function
\eqref{eq:dim-jordan-data} viewed as an integral covector. Thus,
setting
\begin{equation} \label{eq:R}
  \tilde R_\xi \coloneqq S_\xi\Big(\tilde{I(\cA^{\vec X\text{-nil}})}\Big) * \big(\tilde{I(\cA^{\vec X\text{-nil}})}\big)^{-1},
\end{equation}
from \eqref{eq:DT0-PT0-nil} and \eqref{eq:chi-DT0-nil} we obtain
\begin{equation} \label{eq:Z-as-R}
  \scZ_{\sG}(\fq) = \chi_c^+(e_{1,\vec 0} * \Upsilon(\tilde R_{d_1})).
\end{equation}
Our goal is therefore to study $\tilde R_{d_1}$. The key tool is the
following difference equation for $\tilde R_\xi$.

\subsection{}

\begin{lemma} \label{lem:qde}
  Let $\vec\delta_{\rho,\ell}$ be the Jordan data which is $1$ in the
  $(\rho,\ell)$-th entry and $0$ otherwise, and let
  $\epsilon_{\rho,\ell}$ be its dual covector, i.e. $\vec a \mapsto
  a_{\rho,\ell}$. Let
  \begin{equation} \label{eq:K}
    K(\vec a, \vec a') \coloneqq q(\vec a + \vec a') - q(\vec a) - q(\vec a') - \frac{1}{2}\inner{\vec d(\vec a), \vec d(\vec a')}
  \end{equation}
  be the polarization of the quadratic form $q$ corrected by the
  commutation factor in $\tilde{\bT}$. Then
  \begin{equation} \label{eq:qde}
    (1 - S_{\epsilon_{\rho,\ell}}^{-1}) \tilde{I(\cA^{\vec X\text{-nil}})} = \bL^{q(\vec\delta_{\rho,\ell})} \tilde e_{0,\vec\delta_{j,k,\ell}} * S_{K^\flat(\vec\delta_{\rho,\ell})}\Big(\tilde{I(\cA^{\vec X\text{-nil}})}\Big)
  \end{equation}
  where $K^\flat(\vec a)$ is the covector $\vec a' \mapsto K(\vec a,
  \vec a')$.
\end{lemma}

Multiplying both sides of \eqref{eq:qde} by $\tilde{I(\cA^{\vec
    X\text{-nil}})}^{-1}$ yields the difference equation
\begin{equation} \label{eq:qde-for-R}
  1 - \tilde R_{-\epsilon_{\rho,\ell}} = \bL^{q(\vec\delta_{\rho,\ell})} \tilde e_{0,\vec\delta_{\rho,\ell}} * \tilde R_{K^\flat(\vec\delta_{\rho,\ell})}.
\end{equation}

\begin{proof}
  This is a standard calculation hiding behind perhaps not-so-standard
  notation. We compare coefficients of $\tilde e_{0, \vec a}$ on both
  sides. If $a_{\rho,\ell} = 0$, then the left hand side coefficient
  vanishes because $S_{\epsilon_{\rho,\ell}}$ acts as the identity on
  $\tilde e_{0,\vec a}$, and the right hand side has no $\tilde e_{0,
    \vec a}$ term because of the product with $\tilde e_{0,
    \vec\delta_{\rho,\ell}}$. So assume $a_{\rho,\ell} > 0$. Then the
  left hand side coefficient is
  \begin{equation} \label{eq:qde-lhs}
    (1 - \bL^{-a_{\rho,\ell}}) \frac{\bL^{q(\vec a)}}{\prod_{\rho',\ell'} \prod_{k=1}^{a_{\rho',\ell'}} (1 - \bL^{-k})} =  \frac{\bL^{q(\vec a)}}{\prod_{\rho',\ell'} \prod_{k=1}^{a_{\rho',\ell'} - \delta_{(\rho,\ell),(\rho',\ell')}} (1 - \bL^{-k})}
  \end{equation}
  where $\delta_{(\rho,\ell),(\rho',\ell')} = 1$ if $(\rho',\ell') =
  (\rho, \ell)$ and $0$ otherwise. The right hand side coefficient
  comes from $\tilde e_{0,\vec\delta_{\rho,\ell}} * \tilde e_{0, \vec
    a - \vec\delta_{\rho,\ell}}$. Its denominator clearly matches that
  of \eqref{eq:qde-lhs}. The exponent of $\bL$ in its numerator is
  \[ q(\vec\delta_{\rho,\ell}) + \frac{1}{2}\inner{\vec\delta_{\rho,\ell}, \vec a - \vec\delta_{\rho,\ell}} + K^\flat(\vec\delta_{\rho,\ell})(\vec a - \vec\delta_{\rho,\ell}) + q(\vec a - \vec\delta_{\rho,\ell}), \]
  where the first term is from $\bL^{q(\vec\delta_{\rho,\ell})}$, the
  second term is from the quantum torus product, the third term arises
  from the shift operator, and the fourth term was pre-existing. This
  simplifies to $q(\vec a)$ by the definition of $K$, matching the
  numerator of \eqref{eq:qde-lhs}.
\end{proof}

\subsection{}

\begin{corollary} \label{cor:R-regular}
  $\tilde R_\xi$ has coefficients in $\bZ[\bL^{\pm \frac{1}{2}}]$, for
  every integral covector $\xi$.
\end{corollary}

\begin{proof}
  We use induction on the statement that ``all terms of degree $\le N$
  in $\tilde R_{\xi}$ have coefficients in $\bZ[\bL^{\pm
      \frac{1}{2}}]$, for every integral covector $\xi$''. The base
  case $N = 0$ is clear because the degree-$0$ term of $\tilde R_\xi$
  is always $1$. For the inductive step, coefficients of degree-$N$
  terms on the left hand side of \eqref{eq:qde-for-R} are determined
  by coefficients of degree-$(< N)$ terms on the right hand side,
  which lie in $\bZ[\bL^{\pm \frac{1}{2}}]$ by the inductive
  hypothesis. This establishes the inductive step for $\tilde
  R_{-\epsilon_{\rho,\ell}}$. To establish the inductive step for
  $\tilde R_\xi$ for arbitrary $\xi$, we decompose $\xi$ as a finite
  $\bZ$-linear combination of the basis covectors
  $\epsilon_{\rho,\ell}$ and use that
  \begin{equation} \label{eq:R-composition}
    \tilde R_{\xi+\xi'} = S_{\xi'}(\tilde R_\xi) * \tilde R_{\xi'}.
  \end{equation}
  Regularity for terms of degree $\le N$ is preserved under taking
  product, shifts, and inverses.
\end{proof}

\subsection{}
\label{sec:r-basis}

By Corollary~\ref{cor:R-regular}, $\tilde R_\xi$ is regular at $\bL =
1$, even though $\tilde{I(\cA^{\vec X\text{-nil}})}$ is obviously not,
and so it makes sense to define
\[ r_\xi \coloneqq \Upsilon\Big(\tilde R_\xi\Big|_{\bL=1}\Big). \]
Specializing the difference equation \eqref{eq:qde-for-R} and
composition rule \eqref{eq:R-composition} to $\bL = 1$, where $*$
becomes commutative and all shift operators act trivially, we get
\begin{equation} \label{eq:qde-at-L=1}
  r_{\epsilon_{\rho,\ell}}^{-1} = 1 - e_{0,\vec\delta_{\rho,\ell}} \prod_{\rho',\ell'} (r_{\epsilon_{\rho',\ell'}})^{K(\vec\delta_{\rho,\ell},\vec\delta_{\rho',\ell'})}
\end{equation}
In principle, \eqref{eq:qde-at-L=1} is already a recursion which
uniquely determines the series $r_{\epsilon_{\rho,\ell}}$ from
the initial data that their degree-$0$ terms are $1$. But we can
compute the pairing $K$ to make this recursion more explicit.

\subsection{}

\begin{lemma} \label{lem:K}
  Let $M$ and $N$ be $Q^{\text{1D}}$-representations. Then
  \begin{equation} \label{eq:K-simplified}
    K(\vec a(M), \vec a(N)) = h(U \otimes M, N) - h(M, N) - h(\lambda^{-1} \otimes M, N)
  \end{equation}
  where $\vec a(M)$ means the Jordan data of $M$, and likewise for
  $N$.
\end{lemma}

\begin{proof}
  Recall that $(M, N)_{\sG}$ is the natural pairing on the
  representation ring of $\sG$. Unpacking the definition \eqref{eq:K}
  of $K$,
  \begin{align*}
    K(\vec a(M), \vec a(N))
    &= \chi_{\text{1D}}(N, M) - h(M, N) - h(N, M) \\
    &\quad +\frac{1}{2}\Big((U \otimes M, N)_{\sG} - (U \otimes N, M)_{\sG} + h(U \otimes M, N) + h(U \otimes N, M) \Big),
  \end{align*}
  where we used that $\chi_{\text{3D}}(M, N) + (U \otimes M, N)_{\sG}
  = \chi_{\text{1D}}(M, N)$. But
  \[ (U \otimes M, N)_{\sG} - (U \otimes N, M)_{\sG} = \chi_{\text{1D}}(U \otimes M, N) = h(U \otimes M, N) - h(U \otimes N, M), \]
  where the first equality uses $U^\vee = \lambda U$, and the second
  equality is by Lemma~\ref{lem:serre-duality}. Thus
  \begin{align*}
    K(\vec a(M), \vec a(N))
    &= \chi_{\text{1D}}(N, M) + h(U \otimes M, N) - h(M, N) - h(N, M) \\
    &= h(U \otimes M, N) - h(M, N) - h(M, \lambda \otimes N)
  \end{align*}
  where the second equality is Lemma~\ref{lem:serre-duality} again.
\end{proof}

\subsection{}

\begin{lemma} \label{lem:serre-duality}
  $\Ext_{Q^{\text{1D}}}^1(M, N)^\vee = \Hom_{Q^{\text{1D}}}(N, \lambda
  \otimes M)$.
\end{lemma}

\begin{proof}
  Let $\sG$ act on $\bC$ by $\lambda$. The abelian category of
  nilpotent representations of $Q^{\text{1D}}$ is equivalent to the
  abelian category of coherent sheaves on $\bC/\sG$ set-theoretically
  supported at the origin $\{0\}/\sG$. Indeed, both describe
  finite-dimensional $\sG$-equivariant $\bC[x]$-modules where the
  action of $x$ is nilpotent. Since $\bC/\sG$ is a smooth
  one-dimensional Deligne--Mumford stack, Serre duality for
  compactly-supported sheaves $\cF$ and $\cG$ says
  \[ \Ext^1_{\bC/\sG}(\cF, \cG)^\vee \cong \Hom_{\bC/\sG}(\cG, \cF \otimes \omega_{\bC/\sG}). \]
  The canonical bundle $\omega$ corresponds to the $\bC[x]$-module
  $\bC[x] \, dx$. It is trivial but not $\sG$-equivariantly trivial,
  since $dx$ has $\sG$-weight $\lambda$, i.e. $\omega = \lambda
  \otimes \cO$.
\end{proof}

\subsection{}
\label{sec:recurrence}

We can now prove the recurrence \eqref{eq:T-recursion} in
Theorem~\ref{thm:main}. It arises by a change-of-basis from
$\{\epsilon_{\rho,\ell}\}$: define the Jordan covector
\[ \eta_{\rho,\ell}\coloneqq \vec a \mapsto h(\vec S(\rho, \ell), \vec M(\vec a)) \]
for every $\rho \in \Irr(\sG)$ and integer $\ell > 0$, and let 
\begin{equation} \label{eq:T-basis}
  T_{\rho,\ell} \coloneqq r_{\eta_{\rho,\ell}}.
\end{equation}
It is easy to check from \eqref{eq:h-SS} that $\eta_{\rho,\ell+1} +
\eta_{\sshift\rho,\ell-1} - \eta_{\rho,\ell} - \eta_{\sshift\rho,\ell}
= -\epsilon_{\sshift\rho,\ell}$. Consequently,
\begin{equation} \label{eq:T-to-r}
  \frac{T_{\rho,\ell+1} T_{\sshift\rho,\ell-1}}{T_{\rho,\ell}T_{\sshift\rho,\ell}} = r_{\epsilon_{\sshift\rho,\ell}}^{-1}.
\end{equation}
Also, the formula \eqref{eq:K-simplified} for $K$ implies
\[ K^\flat(\vec\delta_{\sshift\rho,\ell}) = \sum_{\nu \in \Irr(\sG)} [U^\vee \otimes \rho : \nu] \eta_{\nu,\ell} - \eta_{\rho,\ell} - \eta_{\sshift\rho,\ell} \]
because $U \otimes \sshift\rho = U^\vee \otimes \rho$. Thus,
\eqref{eq:qde-at-L=1} becomes
\begin{equation} \label{eq:qde-r-to-T}
  r_{\epsilon_{\sshift\rho,\ell}}^{-1} = 1 - e_{0,\vec\delta_{\sshift\rho,\ell}} \frac{\prod_{\nu \in \Irr(\sG)} T_{\nu,\ell}^{[U^\vee \otimes\rho : \nu]}}{T_{\rho,\ell} T_{\sshift\rho,\ell}}.
\end{equation}
Under the identification $e_{0,\vec d} \leftrightarrow \prod_\rho
\fq_\rho^{d_\rho}$, \eqref{eq:T-recursion} follows by combining
\eqref{eq:T-to-r} and \eqref{eq:qde-r-to-T}. (Note that it makes no
difference whether we identify $e_{0,\vec d}$ or $e_{1,\vec d}$ with
$\prod_\rho \fq_\rho^{d_\rho}$.)

\subsection{}
\label{sec:initial-conditions}

Finally, we derive the initial conditions \eqref{eq:T-init} for the
$T_{\rho,\ell}$, along with the formula \eqref{eq:Z-as-T} for
$\scZ_{\sG}$. This is just careful bookkeeping. By definition, since
$\vec S(\rho, 0) = 0$ is the zero representation,
\[ T_{\rho,0} = r_{\eta_{\rho,0}} = r_0 = 1 \]
for all $\rho \in \Irr(\sG)$. Since
$e_{0,\vec\delta_{\sshift\rho,\ell}}$ is identified with
$\fq_{\sshift\rho}^{(\ell)} \in \fm^{\ell}$, from
\eqref{eq:qde-r-to-T} clearly
\begin{equation} \label{eq:r-q-bound}
  r_{\epsilon_{\rho,\ell}} \in 1 + \fm^\ell.
\end{equation}
Moreover, note that if $\ell' \le \ell$ then, by \eqref{eq:h-SS},
\begin{equation} \label{eq:eta-to-d}
  \eta_{\rho,\ell}(\vec\delta_{\rho',\ell'}) = \sum_{k=1}^{\ell'} \delta_{\sshift^k\rho, \sshift^{\ell'}\rho'} = d_\rho(\vec\delta_{\rho',\ell'}).
\end{equation}
Since $\epsilon_{\rho',\ell'}$ is the dual basis vector to
$\vec\delta_{\rho',\ell'}$, \eqref{eq:r-q-bound} implies
$T_{\rho,\ell} \equiv r_{d_\rho} \bmod{\fm^{\ell+1}}$. In particular
$T_{\rho,\ell+1}/T_{\rho,\ell} \in 1 + \fm^{\ell+1}$, and also
$\lim_{\ell \to \infty} T_{\rho,\ell} = r_{d_{\rho}}$ in the
$\fm$-adic topology. For $\rho = 1$, this combined with
\eqref{eq:Z-as-R} yields the desired formula \eqref{eq:Z-as-T}.

Along with the uniqueness argument in \S\ref{sec:uniqueness}, this
concludes the proof of Theorem~\ref{thm:main}.

\section{Symmetries of the T-system}
\label{sec:application}

\subsection{}

\begin{lemma}[``Gauge'' symmetries] \label{lem:gauge}
  If $(\fq, T)$ solves the T-system \eqref{eq:T-recursion}, so does
  $(\Phi_{b,c}(\fq), \Phi_{b,c}(T))$ where
  \begin{equation} \label{eq:gauge}
    \Phi_{b,c}(\fq)_{\rho} \coloneqq \fq_\rho b_\rho b_{\sshift^{-1}\rho} \prod_{\nu \in \Irr(\sG)} b_\nu^{-[U^\vee \otimes \nu : \rho]}, \qquad \Phi_{b,c}(T)_{\rho,\ell} \coloneqq c_\rho T_{\rho,\ell} \prod_{k=0}^{\ell-1} b_{\sshift^k \rho},
  \end{equation}
  for any $b \coloneqq (b_\rho)_\rho \subset 1 + \fm$ and any $c
  \coloneqq (c_\rho)_\rho \subset 1 + \fm$ such that
  \begin{equation} \label{eq:c-constraint}
    c_\rho c_{\sshift^{-1}\rho} = \prod_{\nu \in \Irr(\sG)} c_\nu^{[U^\vee \otimes \nu : \rho]}.
  \end{equation}
\end{lemma}

\begin{proof}
  These symmetries arise from looking for the most general possible
  transformations
  \[ \fq_\rho \mapsto f_\rho \fq_\rho, \qquad T_{\rho,\ell} \mapsto a_{\rho,\ell} T_{\rho,\ell}, \]
  where the $f_\rho$ and $a_{\rho,\ell}$ must be units, i.e. live in
  $1 + \fm$, to ensure that this transformation is invertible. For
  this transformation to preserve the T-system \eqref{eq:T-recursion},
  we must have
  \[ a_{\rho,\ell+1} a_{\sshift\rho,\ell-1} = a_{\rho,\ell} a_{\sshift\rho,\ell} = \prod_{k=1}^{\ell} f_{\sshift^k\rho} \prod_{\nu \in \Irr(\sG)} a_{\nu,\ell}^{[U^\vee \otimes \rho : \nu]}, \]
  by equating the resulting coefficients of each of the three terms.
  The first equality implies
  \begin{equation} \label{eq:a-sol}
    a_{\rho,\ell} = c_\rho \prod_{k=0}^{\ell-1} b_{\sshift^k\rho}, \qquad b_\rho \coloneqq \frac{a_{\rho,1}}{a_{\rho,0}}, \; c_\rho \coloneqq a_{\rho,0}.
  \end{equation}
  Comparing the second equality for $\ell$ and for $\ell+1$, and
  substituting \eqref{eq:a-sol}, we obtain
  \begin{equation} \label{eq:f-sol}
    b_{\sshift^\ell\rho} b_{\sshift^{\ell+1}\rho} = f_{\sshift^{\ell+1}\rho} \prod_{\nu \in \Irr(\sG)} b_{\sshift^{\ell}\rho}^{[U^\vee \otimes \rho : \nu]}.
  \end{equation}
  Finally, substituting \eqref{eq:f-sol} back into the second
  equality, we obtain the constraint \eqref{eq:c-constraint}.
\end{proof}

\subsection{}

The ``gauge'' symmetries of Lemma~\ref{lem:gauge} do not necessarily
preserve the initial conditions \eqref{eq:T-init} required by
Theorem~\ref{thm:main}. In fact, only the trivial gauge symmetry does.
This is easy to see: the condition $T_{\rho,0} = 1$ forces $c_\rho =
1$, and the condition $T_{\rho,\ell+1}/T_{\rho,\ell} \in 1 +
\fm^{\ell+1}$ forces $b_{\sshift^\ell\rho} \in 1 + \fm^{\ell+1}$ for
all $\rho$ and $\ell$, thus $b_\rho = 1$.

To obtain non-trivial symmetries preserving the initial conditions, we
must therefore find other non-trivial symmetries not of the form
\eqref{eq:gauge}.

\subsection{}

\begin{lemma}[``Reversal'' symmetry]
  If $(\fq, T)$ solves the T-system \eqref{eq:T-recursion}, so does
  $(\hat{\fq}, \hat{T})$ where
  \begin{equation} \label{eq:reversal}
    \hat{\fq}_{\rho} \coloneqq \fq_{\rho^\vee}, \qquad \hat T_{\rho,\ell} \coloneqq T_{\sshift^{-\ell} \rho^\vee,\ell}.
  \end{equation}
\end{lemma}

Clearly $(\fq, T) \mapsto (\hat{\fq}, \hat{T})$ is an involution.
However, note that it does not preserve the initial conditions
\eqref{eq:T-init}.

\begin{proof}
  We simply calculate. Performing the involution on
  \eqref{eq:T-recursion} produces
  \begin{equation} \label{eq:That-recursion}
    T_{\sshift^{-\ell-1} \rho^\vee,\ell+1} T_{\sshift^{-\ell}\rho^\vee,\ell-1} \stackrel{?}{=} T_{\sshift^{-\ell}\rho^\vee,\ell} T_{\sshift^{-\ell-1}\rho^\vee,\ell} - \fq_{\sshift^{-\ell}\rho^\vee}^{(\ell)} \prod_{\nu \in \Irr(\sG)} T_{\sshift^{-\ell}\nu^\vee,\ell}^{[U^\vee \otimes \rho : \nu]}.
  \end{equation}
  The exponent is $[U^\vee \otimes \rho : \nu] = [U \otimes \rho^\vee
    : \nu^\vee] = [U^\vee \otimes \sshift^{-\ell-1}\rho^\vee :
    \sshift^{-\ell}\nu^\vee]$, where in the last equality we used that
  $U^\vee = \lambda \otimes U$. Hence \eqref{eq:That-recursion} is
  just \eqref{eq:T-recursion} for $\sshift^{-\ell-1}\rho^\vee$ instead
  of $\rho$.
\end{proof}

\subsection{}

\begin{proposition}[``Gauged reversal'' symmetry] \label{prop:gauged-reversal}
  If $(\fq, T)$ solves the T-system \eqref{eq:T-recursion} with
  initial conditions \eqref{eq:T-init}, so does $(\fq^!, T^!)$ where
  \begin{equation} \label{eq:gauged-reversal}
    \fq^!_{\rho} \coloneqq \fq_{\rho^\vee} \prod_{\nu \in \Irr(\sG)} r_{d_\nu}^{\inner{\vec\delta_{\nu}, \vec\delta_{\rho^\vee}}}, \qquad T^!_{\rho,\ell} \coloneqq \frac{r_{d_{\rho^\vee}}}{r_{d_{\sshift^{-\ell}\rho^\vee}}} T_{\sshift^{-\ell}\rho^\vee,\ell}.
  \end{equation}
  Here $r_{d_\rho} = \lim_{\ell \to \infty} T_{\rho,\ell}$ (see
  \S\ref{sec:initial-conditions}), $\inner{-, -}$ is the
  skew-symmetrized Euler form for $Q^{\text{3D}}$ (see
  \S\ref{sec:quantum-torus}), and $\vec\delta_\rho$ is the dimension
  vector which is $1$ in the $\rho$-th entry and $0$ otherwise.
\end{proposition}

\begin{proof}
  Compose the ``gauge'' symmetry \eqref{eq:gauge} with the
  ``reversal'' symmetry \eqref{eq:reversal}:
  \begin{equation} \label{eq:gauged-reversal-general}
    \fq^!_\rho \coloneqq \fq_{\rho^\vee} b_{\rho^\vee} b_{\sshift^{-1}\rho^\vee} \prod_{\nu} b_{\nu}^{-[U^\vee \otimes \nu : \rho^\vee]}, \qquad T^!_{\rho,\ell} \coloneqq c_{\sshift^{-\ell}\rho^\vee} T_{\sshift^{-\ell}\rho^\vee,\ell} \prod_{k=1}^\ell b_{\sshift^{-k}\rho^\vee}.
  \end{equation}
  It turns out there is a unique choice of $b$ and $c$ which preserve
  the initial conditions \eqref{eq:T-init}. Clearly the first initial
  condition $T^!_{\rho,0} = 1$ implies $c_{\rho^\vee} = 1$ for all
  $\rho$. The other initial condition for $T^!$ says $b_{\rho}
  T_{\rho,\ell+1}/T_{\sshift\rho,\ell} \in 1 + \fm^{\ell+1}$ for all
  $\rho$ and $\ell$. Since $T_{\rho,\ell} \equiv r_{d_\rho}
  \bmod{\fm^{\ell+1}}$ (see \S\ref{sec:initial-conditions}), we obtain
  that $b_{\rho} = r_{d_{\sshift\rho}}/r_{d_\rho}$ for all $\rho$.
  Substituting back into \eqref{eq:gauged-reversal-general} gives the
  desired formula for $T^!$, and the formula
  \[ \fq^!_\rho = \fq_{\rho^\vee} \prod_{\nu \in \Irr(\sG)} r_{d_{\nu}}^{\delta_{\nu,\sshift\rho^\vee} - \delta_{\nu,\sshift^{-1}\rho^\vee} + [U^\vee \otimes \nu : \rho^\vee] - [U^\vee \otimes \sshift^{-1}\nu : \rho^\vee]} \]
  where $\delta_{\nu,\rho} = 1$ if $\nu = \rho$ and $0$ otherwise.
  Note that $[U^\vee \otimes \nu : \rho^\vee] = [U \otimes \rho^\vee :
    \nu]$ by Hom-tensor adjunction, and $[U^\vee \otimes
    \sshift^{-1}\nu : \rho^\vee] = [U \otimes \nu : \rho]$ since
  $U^\vee = \lambda \otimes U$. Thus the exponent equals
  $\inner{\vec\delta_\nu, \vec\delta_\rho} =
  \chi_{\text{3D}}(\vec\delta_{\nu},\vec\delta_{\rho^\vee}) -
  \chi_{\text{3D}}(\vec\delta_{\rho^\vee},\vec\delta_\nu)$ because
  \[ \chi_{\text{3D}}(\vec\delta_{\nu},\vec\delta_{\rho^\vee}) = \delta_{\nu,\rho^\vee} - [(\bC^3)^\vee \otimes \nu : \rho^\vee] = \delta_{\nu,\rho^\vee} - \delta_{\sshift\nu,\rho^\vee} - [U \otimes \nu : \rho^\vee]. \qedhere \]
\end{proof}

\subsection{}

\begin{corollary} \label{cor:symmetry}
  $\scZ_{\sG}(\fq^!) = \scZ_{\sG}(\fq)$.
\end{corollary}

\begin{proof}
  By Theorem~\ref{thm:main}, the solution to the T-system
  \eqref{eq:T-recursion} with initial conditions \eqref{eq:T-init} is
  unique. If $(\fq, T)$ is such a solution, so is $(\fq^!, T\big|_{\fq
    \mapsto \fq^!})$ by a simple substitution of variables. But by
  Proposition~\ref{prop:gauged-reversal}, so is $(\fq^!, T^!)$. Hence
  \[ T_{\rho,\ell}^! = T_{\rho,\ell}\Big|_{\fq \mapsto \fq^!}. \]
  Taking $\ell \to \infty$ and using $\lim_{\ell \to \infty}
  T_{\rho,\ell} = r_{d_\rho}$, this becomes $r_{d_{\rho^\vee}} =
  r_{d_\rho}\big|_{\fq \mapsto \fq^!}$. Now take $\rho = 1$.
\end{proof}

\subsection{}

\begin{proof}[Proof of Theorem~\ref{thm:equidistribution}]
  Write $\fq^{\vec d} \coloneqq \prod_{\rho} \fq_\rho^{d_\rho}$ for
  short. From \eqref{eq:gauged-reversal},
  \begin{equation} \label{eq:gauged-reversal-q}
    (\fq^!)^{\vec d} = \fq^{\vec d^\vee} \prod_{\nu \in \Irr(\sG)} r_{d_\nu}^{\inner{\vec\delta_\nu, \vec d^\vee}}.
  \end{equation}
  It is straightforward to check that $\chi_{\text{3D}}(\vec e^\vee,
  \vec f^\vee) = \chi_{\text{3D}}(\vec f, \vec e)$ for any dimension
  vectors $\vec e$ and $\vec f$, so $\inner{\vec e^\vee, \vec f^\vee}
  = -\inner{\vec e, \vec f}$, and therefore $\inner{\vec e, -} = 0$ if
  and only if $\inner{\vec e^\vee, -} = 0$. Since we assumed
  $\inner{\vec d, -} = 0$, from \eqref{eq:gauged-reversal-q} we
  conclude that $(\fq^!)^{\vec d} = \fq^{\vec d^\vee}$.

  In light of Corollary~\ref{cor:symmetry}, it remains to check that
  $(\fq^!)^{\vec e}$ for $\vec e < \vec d$ does not contain $\fq^{\vec
    d^{\vee}}$. It seems easiest to ``cheat'' and prove this in the
  quantum torus $\bT$ rather than in its specialization to $\bL = 1$
  where the T-system lives. In $\bT$, by the definition \eqref{eq:R}
  of $\tilde R$, we have the identity
  \begin{equation} \label{eq:Ad-IA}
    e_{0,\vec e^\vee} * \Upsilon(\tilde R_{\xi}) = I(\cA^{\vec X\text{-nil}}) * e_{0,\vec e^\vee} * I(\cA^{\vec X\text{-nil}})^{-1}
  \end{equation}
  where $\xi \coloneqq \inner{-, \vec e^\vee} = \sum_\nu
  \inner{\vec\delta_\nu, \vec e^\vee} d_\nu$. The key observation is
  that the operation $[e_{0,\vec d^\vee}]$ of extracting the
  coefficient of $e_{0,\vec d^\vee}$ satisfies
  \[ [e_{0,\vec d^\vee}](F * G) = [e_{0,\vec d^\vee}](G * F) \]
  for any $F, G \in \bT$, because if $\vec e + \vec f = \vec d^\vee$
  then $\inner{\vec e, \vec f} = \inner{\vec e, \vec d^\vee - \vec e}
  = \inner{\vec e, \vec e} = 0$. Thus \eqref{eq:Ad-IA} says
  \[ [e_{0,\vec d^\vee}] \Big( e_{0,\vec e^\vee} * \Upsilon(\tilde R_{\xi})\Big) = [e_{0,\vec d^\vee}](e_{0,\vec e^\vee}). \]
  The right hand side is clearly $0$ unless $\vec e = \vec d$. The
  left hand side is regular at $\bL = 1$
  (Corollary~\ref{cor:R-regular}), and upon specialization becomes
  identified with $\fq^{\vec e^\vee} r_\xi$, which by
  \eqref{eq:gauged-reversal-q} is exactly $(\fq^!)^{\vec e}$. Hence we
  have shown $[\fq^{\vec d^\vee}] (\fq^!)^{\vec e} = 0$ for $\vec e <
  \vec d$, as desired.
\end{proof}

\subsection{}

\begin{remark}
  From the proof of Theorem~\ref{thm:equidistribution} above, we see
  that in the quantum torus $\bT$, the symmetry $(\fq, T) \mapsto
  (\fq^!, T^!)$ is nothing more than the automorphism $\bT \to \bT$
  given by
  \[ F \mapsto I(\cA^{\vec X\text{-nil}}) * F * I(\cA^{\vec X\text{-nil}})^{-1} \]
  composed with the duality (anti)involution $e_{0, \vec e} \mapsto
  e_{0, \vec e^\vee}$. This conjugation structure is only visible
  before specializing to $\bL = 1$, because \eqref{eq:X-nilpotent}
  clearly shows that $I(\cA^{\vec X\text{-nil}})$ has poles at $\bL =
  1$.
\end{remark}

\appendix

\section{Appendix: nilpotent reduction}
\label{sec:nilp-red-motivic}

\subsection{}

In this appendix, we upgrade the reduction-to-the-nilpotent-locus
argument in \S\S\ref{sec:nilpotent-reduction}--\ref{sec:nilp}. Namely,
comparing \eqref{eq:chi-DT0} and \eqref{eq:chi-DT0-nil} gives an
equality
\[ \chi_c^+\left((\bL^{\frac{1}{2}} - \bL^{-\frac{1}{2}})I(\cDT_0)\right) = \chi_c^+\left((\bL^{\frac{1}{2}} - \bL^{-\frac{1}{2}})I(\cDT_0^{\vec X\text{-nil}})\right). \]
But, in fact, $(\bL^{\frac{1}{2}} - \bL^{-\frac{1}{2}})I(\cDT_0)$ and
$(\bL^{\frac{1}{2}} - \bL^{-\frac{1}{2}})I(\cDT_0^{\vec
  X\text{-nil}})$ can be directly related in the motivic ring
$K_0(\cat{Var})[\bL^{\pm\frac{1}{2}}]$, i.e. before taking $\chi_c^+$,
as follows. Note that this upgraded argument is not needed for the
proof of Theorem~\ref{thm:main}.

\subsection{}
\label{sec:nilp-dim-red}

First, we perform dimensional reduction. Let $\fM_{0,\vec d}^{\vec
  X\text{-nil}}, \fM_{0,\vec d}^{\vec X\text{-inv}} \subset \fM_{0,
  \vec d}$ be the moduli substacks parameterizing representations
where $\vec X$ is nilpotent and invertible, respectively. Any $\vec V
\in \cat{Rep}_{\text{fd}}(Q^{\text{3D}})$ admits a decomposition
\begin{gather*}
  \vec V = \vec V^{\vec X\text{-nil}} \oplus \vec V^{\vec X\text{-inv}}, \\
  \vec X = \begin{pmatrix} \vec X^{\text{nil}} & 0 \\ 0 & \vec X^{\text{inv}} \end{pmatrix}, \quad \vec Y = \begin{pmatrix} \vec Y_1 & \vec Q_y \\ \vec P_y & \vec Y_2 \end{pmatrix}, \quad \vec Z = \begin{pmatrix} \vec Z_1 & \vec Q_z \\ \vec P_z & \vec Z_2 \end{pmatrix},
\end{gather*}
where $\vec X^{\text{nil}}$ has all generalized eigenvalues zero,
i.e. is nilpotent, and $\vec X^{\text{inv}}$ has all generalized
eigenvalues non-zero, i.e. is invertible. Thus, there is a
stratification $\fM_{0, \vec d} = \bigsqcup_{\vec d = \vec
  d^{\text{nil}} + \vec d^{\text{inv}}} \fE_{\vec d^{\text{nil}},
  \vec d^{\text{inv}}}$ where $\fE_{\vec d^{\text{nil}}, \vec
  d^{\text{inv}}}$ is the vector bundle over $\fM_{0,\vec
  d^{\text{nil}}}^{\vec X\text{-nil}} \times \fM_{0,\vec
  d^{\text{inv}}}^{\vec X\text{-inv}}$ whose fibers
\[ \cP \oplus \cQ \coloneqq \Hom_{\sG}(U \otimes \vec V^{\vec X\text{-nil}}, \vec V^{\vec X\text{-inv}}) \oplus \Hom_{\sG}(U \otimes \vec V^{\vec X\text{-inv}}, \vec V^{\vec X\text{-nil}}) \]
parameterize the off-diagonal data $((\vec P_y, \vec P_z), (\vec
Q_y, \vec Q_z))$ of $\vec Y$ and $\vec Z$. We claim that relative
dimensional reduction (Lemma~\ref{lem:dim-red}) is applicable along
$\cQ$. Indeed,
\[ \phi_{0,\vec d}\Big|_{\fE_{\vec d^{\text{nil}}, \vec d^{\text{inv}}}} = \phi_{0,\vec d^{\text{nil}}} + \phi_{0,\vec d^{\text{inv}}} + \tr\left((\vec P_z \vec X^{\text{nil}} - \vec X^{\text{inv}} \vec P_z) \vec Q_y - (\vec P_y \vec X^{\text{nil}} - \vec X^{\text{inv}} \vec P_y) \vec Q_z\right). \]
Write the last term as $s(\vec X, \vec P)(\vec Q)$. The trace
pairing is perfect, so $s(\vec X, \vec P) = 0$ if and only if $\vec
P \vec X^{\text{nil}} = \vec X^{\text{inv}} \vec P$. This equation
implies $(\vec X^{\text{inv}})^k \vec P = \vec P (\vec
X^{\text{nil}})^k$ for all $k > 0$, but this right hand side
vanishes for $k \gg 0$ because $\vec X^{\text{nil}}$ is nilpotent.
Since $(\vec X^{\text{inv}})^k$ is invertible, we conclude $\vec P =
0$. Thus the scheme-theoretic zero locus of $s$ is just the base
$\fM_{0,\vec d^{\text{nil}}}^{\vec X\text{-nil}} \times \fM_{0,\vec
  d^{\text{inv}}}^{\vec X\text{-inv}}$.

\subsection{}

\begin{proposition}
  Let $\cA^{\vec X\text{-inv}}$ be the $\vec X$-invertible version of
  $\cA$ (like in \S\ref{sec:nilp}). Then
  \begin{equation} \label{eq:I-decomp}
    I(\cA) = I(\cA^{\vec X\text{-nil}}) * I(\cA^{\vec X\text{-inv}}).
  \end{equation}
  Moreover, $I(\cA^{\vec X\text{-inv}})$ is central in the quantum
  torus $\bT$.
\end{proposition}

\begin{proof}
  This is by the definition \eqref{eq:I} of $I$, the dimensional
  reduction setup of \S\ref{sec:nilp-dim-red}, and the following
  numerical calculation. Since $\vec X^{\text{inv}}$ is invertible,
  $\lambda \vec d^{\text{inv}} = \vec d^{\text{inv}}$. Thus, for any
  dimension vector $\vec d'$, using $U^\vee = U \det(U)^{-1} =
  U\lambda$,
  \begin{align*}
    \chi(\vec d^{\text{inv}}, \vec d')
    &= (\vec d^{\text{inv}}, \vec d')_{\sG} - (\lambda \vec d^{\text{inv}}, \vec d') - (U \vec d^{\text{inv}}, \vec d')
    = - (U \vec d^{\text{inv}}, \vec d')_{\sG} \\
    \chi(\vec d', \vec d^{\text{inv}})
    &= (\vec d', \vec d^{\text{inv}})_{\sG} - (\vec d', \bC^3 \vec d^{\text{inv}})_{\sG} \\
    &= (\vec d', \vec d^{\text{inv}})_{\sG} - (\vec d', \lambda^{-1} \vec d^{\text{inv}})_{\sG} - (\vec d', U \lambda \vec d^{\text{inv}})_{\sG} \\
    &= (\vec d', \vec d^{\text{inv}})_{\sG} - (\vec d', \vec d^{\text{inv}})_{\sG} - (\vec d', U \vec d^{\text{inv}})_{\sG}
    = -(U \vec d^{\text{inv}}, \vec d')_{\sG},
  \end{align*}
  We conclude that $\bL^{\frac{1}{2} \chi(\vec d, \vec d)} \bL^{\dim
    \cQ} = \bL^{\frac{1}{2} \chi(\vec d^{\text{nil}}, \vec
    d^{\text{nil}})} \bL^{\frac{1}{2} \chi(\vec d^{\text{inv}}, \vec
    d^{\text{inv}})}$, and also that $e_{0, \vec d^{\text{inv}}}$ and
  therefore $I(\cA)^{\vec X\text{-inv}}$ is central in the quantum
  torus $\bT$. Then \eqref{eq:I-decomp} follows immediately from
  dimensional reduction (Lemma~\ref{lem:dim-red}).
\end{proof}

\subsection{}

Combining \eqref{eq:DT0-PT0}, \eqref{eq:I-decomp}, and that
$I(\cA)^{\vec X\text{-inv}}$ is central,
\begin{align}
  &(\bL^{\frac{1}{2}} - \bL^{-\frac{1}{2}}) I(\cDT_0) \nonumber \\
  &= I(\cA^{\vec X\text{-nil}}) * I(\cA^{\vec X\text{-inv}}) * e_{1,\vec 0} * I(\cA^{\vec X\text{-nil}})^{-1} * I(\cA^{\vec X\text{-inv}})^{-1} \nonumber \\
  &= \Big(I(\cA^{\vec X\text{-nil}}) * e_{1,\vec 0} * I(\cA^{\vec X\text{-nil}})^{-1}\Big) * \Big(I(\cA^{\vec X\text{-inv}})\Big|_{e_{0,\vec d} \mapsto \bL^{d_1} e_{0,\vec d}} * I(\cA^{\vec X\text{-inv}})^{-1}\Big) \label{eq:DT0-PT0-nil-inv}
\end{align}
where in the second equality we commuted $I(\cA^{\vec X\text{-inv}})$
past $e_{1,\vec 0}$. We recognize the first bracketed term as
$(\bL^{\frac{1}{2}} - \bL^{-\frac{1}{2}}) I(\cDT_0^{\vec
  X\text{-nil}})$, by \eqref{eq:DT0-PT0-nil}. The second bracketed
term is in general non-trivial. We denote it $R_{d_1}^{\vec
  X\text{-inv}}$ following the notation in \S\ref{sec:S}. Restricting
Corollary~\ref{cor:DT0-PT0} to the $\vec X$-invertible locus,
\[ (\bL^{\frac{1}{2}} - \bL^{-\frac{1}{2}}) I(\cDT_0^{\vec X\text{-inv}}) = e_{1,\vec 0} * R_{d_1}^{\vec X\text{-inv}}. \]
Like in \S\ref{sec:behrend}, let $\ncHilb_{\vec d}^{\vec X\text{-inv}}
\subset \ncHilb_{\vec d}$ be the locus where $\vec X$ is invertible,
so that, by the definition \eqref{eq:I} of $I$,
\begin{equation} \label{eq:R-Xinv}
  R_{d_1}^{\vec X\text{-inv}} = \sum_{\vec d} \bL^{\frac{1}{2} \chi_{\text{3D}}(\vec d,\vec d)} \left([\varphi_{1,\vec d}^{-1}(0)] - [\varphi_{1,\vec d}^{-1}(1)]\right) e_{0,\vec d}
\end{equation}
where $\varphi_{1,\vec d}\colon \ncHilb_{\vec d}^{\vec X\text{-inv}}
\to \bC$ is the restriction of $\phi_{1,\vec d}\colon \fM_{1,\vec d}
\to \bC$.

\subsection{}

\begin{lemma}[Motivic $\bC^\times$-localization] \label{lem:motivic-loc}
  Let $Y$ be a quasi-projective variety with a $\bC^\times$-action.
  Then in $K_0(\cat{Var})$,
  \[ [Y] \equiv [Y^{\bC^\times}] \bmod{\bL - 1}. \]
\end{lemma}

This is a special case of \cite[Theorem 2]{BialynickiBirula1973}
written in motivic language. We summarize the proof for the reader's
convenience.
  
\begin{proof}
  The complement $Y \setminus Y^{\bC^\times}$ may be stratified into
  $\bC^\times$-invariant locally closed subvarieties with constant
  stabilizer $\mu_n \subset \bC^\times$. After further stratification,
  we may assume that each stratum is a torsor for $\bC^\times/\mu_n
  \cong \bC^\times$. Since $\bC^\times$-torsors are Zariski-locally
  trivial, the class of each stratum is divisible by $[\bC^\times] =
  \bL - 1$.
\end{proof}

\subsection{}

\begin{corollary}
  $(\bL^{\frac{1}{2}} - \bL^{-\frac{1}{2}})I(\cDT_0) \equiv
  (\bL^{\frac{1}{2}} - \bL^{-\frac{1}{2}}) I(\cDT_0^{\vec
    X\text{-nil}}) \bmod{\bL - 1}$ in $K_0(\cat{Var})[\bL^{\pm
      \frac{1}{2}}]$.
\end{corollary}

\begin{proof}
  Apply Lemma~\ref{lem:motivic-loc} to $\varphi_{1,\vec d}^{-1}(0)$
  and $\varphi_{1,\vec d}^{-1}(1)$. The $\bC^\times$-action from
  \S\ref{sec:nilpotent-reduction} preserves these fibers. For $\vec d
  \neq 0$, it has no fixed points, because $\det \vec X$ is a
  nowhere-vanishing function of strictly positive $\bC^\times$-weight.
  Thus \eqref{eq:R-Xinv} implies
  \[ R_{d_1}^{\vec X\text{-inv}} \in 1 + (\bL - 1) \sum_{\vec d \neq 0} K_0(\cat{Var})[\bL^{\pm\frac{1}{2}}] e_{0,\vec d}, \]
  i.e. $R_{d_1}^{\vec X\text{-inv}}$ remains well-defined under the
  specialization $\bL \mapsto 1$ and in fact becomes trivial. The
  desired equality then follows from \eqref{eq:DT0-PT0-nil-inv}.
\end{proof}

\phantomsection
\addcontentsline{toc}{section}{References}

\begin{small}
\bibliographystyle{alpha}
\bibliography{DT0}
\end{small}

\end{document}